\documentclass{interact}
\usepackage[T1]{fontenc}
\usepackage[utf8]{inputenc}
\usepackage{lmodern}
\usepackage{mathtools}
\usepackage[numbers,sort&compress]{natbib}
\bibpunct[, ]{[}{]}{,}{n}{,}{,}

\usepackage[hidelinks]{hyperref}
\hypersetup{pdftitle={Smooth variations on the Sierpinski triangle},pdfauthor={Bernat Espigule}}
\theoremstyle{plain}
\newtheorem{theorem}{Theorem}[section]
\newtheorem{lemma}[theorem]{Lemma}
\newtheorem{proposition}[theorem]{Proposition}
\newtheorem{mainresult}{Theorem}

\theoremstyle{remark}
\newtheorem{remark}[theorem]{Remark}
\newtheorem{question}{Question}
\numberwithin{equation}{section}
\newcommand{\C}{\mathbb{C}}
\newcommand{\R}{\mathbb{R}}
\newcommand{\Ann}{\mathbb{A}}

\newcommand{\Sym}{J}
\newcommand{\br}[2]{\langle #1,#2\rangle}
\DeclareMathOperator{\inter}{int}
\DeclareMathOperator{\re}{Re}
\DeclareMathOperator{\im}{Im}
\suppldatatrue
\begin{document}
\title{Smooth variations on the Sierpi\'nski triangle}
\author{\name{Bernat Espigul\'e\thanks{CONTACT Bernat Espigul\'e. Email: bernat@espigule.com.
ORCID: \href{https://orcid.org/0000-0002-8036-7851}{0000-0002-8036-7851}}}
\affil{Department of Computer Science, Applied Mathematics and Statistics, Universitat de Girona, Girona, Catalonia, Spain}}
\maketitle
{\noindent\itshape In memory of Robert L. Devaney (1948--2025)\par}\vspace{13pt}
\begin{abstract}
In 2013 I designed a sculpture whose sections turn the Sierpi\'nski triangle continuously into a fractal dendrite with right
angles. The sections belong to a holomorphic family of connected self-similar sets $K_c$,
$1/2<|c|<2$, generated by three similarities. We determine all parameters $c$ near which the pieces of $K_c$ keep
meeting in the same way. They form two Jordan domains $\Omega$ and $\Upsilon$ in the upper half-plane and their
reflections in the real axis, all bounded by algebraic arcs. Within each domain the sets are
quasiconformally equivalent copies of the universal dendrite of order four. For $c\in\Omega$ and
$c'\in\Upsilon$, no homeomorphism of the plane carries $K_c$ onto $K_{c'}$. At every branch point
the pieces touch in $\Omega$ and cross in $\Upsilon$. Yet if $|c|=|c'|$, matching points by their
addresses gives an isometry for the intrinsic path metrics. Between the two faces of the sculpture
the dendrite bends, preserving the length of every arc up to scale. The Sierpi\'nski triangle lies at a
corner of $\Omega$. Along one open side issuing from this corner the sets are pairwise
nonhomeomorphic gaskets, each with trivial homeomorphism group. Outside the four domains, parameters
with exact overlaps are dense.
\end{abstract}
\begin{amscode}
28A80; 37F46; 54F50; 30C62
\end{amscode}
\section{Introduction}

\subsection{A sculpture}

\begin{figure}[t]
\centering
\includegraphics[width=\textwidth]{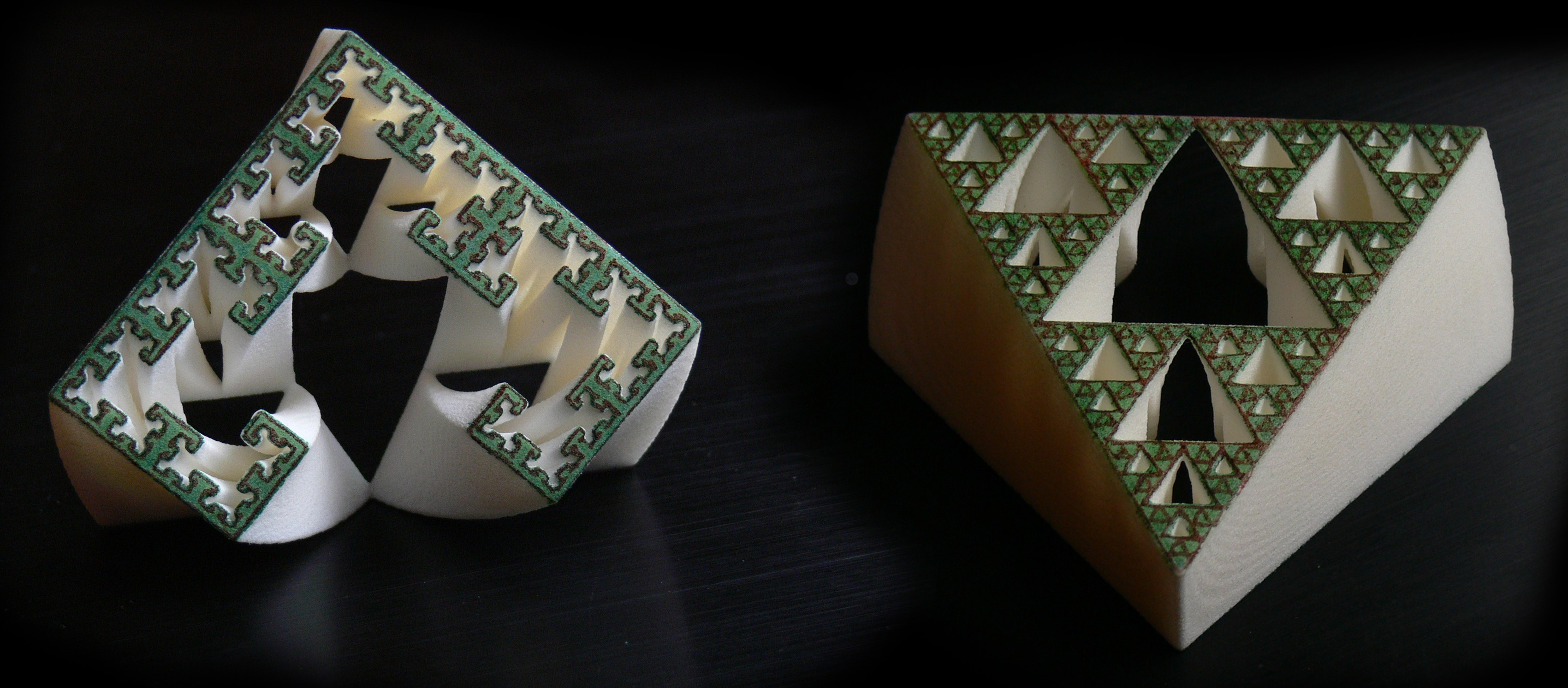}\\[3pt]
\includegraphics[width=\textwidth]{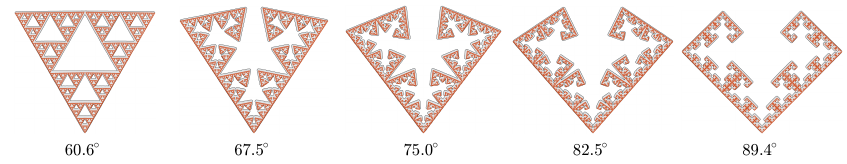}
\caption{Above, the two faces of the sculpture, photographed in 2013 (laser-sintered nylon,
$7.6\times6\times2.1$ cm). Below, five sections of the print file (grey) and the sets $K_c$ with
$c=e^{i\theta}$ (red), for the angles $\theta$ indicated.}
\label{fig:stack}
\end{figure}

The object in Figure~\ref{fig:stack} has two faces. One is the Sierpi\'nski triangle and the other is a tree with
right angles. Every section in between is a self-similar set made of three copies of itself at half the size, and
from one section to the next only the angle between the copies changes. I designed it in Heidelberg in 2013, and
it was shown at the Joint Mathematics Meetings in Baltimore in January 2014~\cite{JMM}.

When Bob Devaney visited the holomorphic dynamics group in Barcelona, I showed him the sculpture, together with
the families of connected self-similar sets of my master's thesis~\cite{Master}. He liked them. This paper is
dedicated to his memory. It is about the questions that the object raises. What remains the same from one section
to the next, and how far can the motion be continued?

Devaney had himself invited his readers to look at fractals in this way. In \emph{Chaos in the
Classroom}~\cite{Chaos} he adds rotations to the rules of the chaos game, and he proposes to make films in which
every frame is the outcome of a chaos game and the rules change slightly from one frame to the next. The sculpture
is a film of this kind, with height in place of time.

\subsection{The family}

For a complex number $c$ with $1/2<|c|<2$ consider the three similarities
\begin{equation}\label{eq:maps}
 f_0(y)=\frac y2,\qquad f_1(y)=c-\frac c2\,y,\qquad f_2(y)=1-\frac1{2c}\,y .
\end{equation}
They are contractions, with ratios $1/2$, $|c|/2$ and $1/(2|c|)$. Let $K_c$ be their attractor, the unique nonempty
compact set with $K_c=f_0(K_c)\cup f_1(K_c)\cup f_2(K_c)$, see~\cite{Hutchinson}. For $c=e^{i\pi/3}$ it is the Sierpi\'nski triangle with
vertices $0$, $1$ and $c$. When $|c|=1$ all three ratios are $1/2$, and the sections of the sculpture are similar to
the sets $K_c$ with $c=e^{i\theta}$ and $60^\circ\le\theta\le90^\circ$. For every $c$ the segments $[0,1]$ and
$[0,c]$ lie in $K_c$, and
\begin{equation}\label{eq:builtin}
 f_0(c)=f_1(1)=\frac c2,\qquad f_0(1)=f_2(c)=\frac12 .
\end{equation}
Hence the piece $f_0(K_c)$ meets the other two, and $K_c$ is connected for all $c$~\cite{Hata}. What depends on $c$ is
whether the pieces have other points in common.

\begin{figure}[t]
\centering
\includegraphics[width=\textwidth]{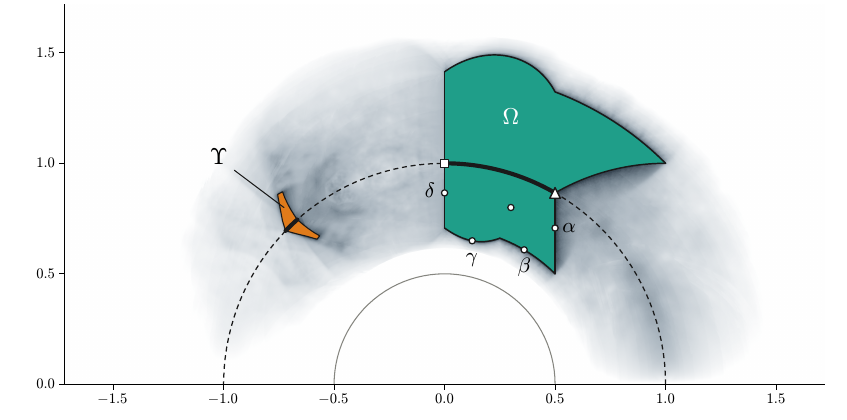}
\caption{The parameters $c$ with $\im c>0$, without the outermost part of the annulus $1/2<|c|<2$. The stable set consists of
$\Omega$ (green), $\Upsilon$ (orange) and their mirror images. The two arcs of the unit circle in $\Omega$ and $\Upsilon$ are drawn as thick lines. The first one is the
sculpture, from the Sierpi\'nski triangle (marked by a triangle) to the tree with right angles (marked by a square). White dots mark the
parameters of the sets in Figures~\ref{fig:pieces} and~\ref{fig:sides}. The grey values show how many pairs of small pieces are close to
each other, apart from the pairs that meet because of~\eqref{eq:builtin} (darker for fewer pairs). They were computed in floating point arithmetic and play no role in the proofs.}
\label{fig:plane}
\end{figure}

For a word $w=w_1\cdots w_n$ in the digits $0,1,2$ we write $f_w=f_{w_1}\circ\cdots\circ f_{w_n}$, and we call $f_w(K_c)$ a \emph{piece} of $K_c$.
An infinite sequence $\omega=\omega_1\omega_2\cdots$ of digits is an \emph{address} of the point
$\pi_c(\omega)=\lim_{n}f_{\omega_1\cdots\omega_n}(0)$, and every point of $K_c$ has at least one address.
We call the parameter $c$ \emph{stable} if there is a neighbourhood of $c$ such that for all $c'$ in it and all addresses $\omega,\tau$ the equations
$\pi_{c'}(\omega)=\pi_{c'}(\tau)$ and $\pi_c(\omega)=\pi_c(\tau)$ are equivalent. The topology of $K_c$ does not change near a stable parameter, and points
with the same address correspond to each other. The stable parameters form an open set, the \emph{stable set}. Our aim is to determine it and to describe
the sets $K_c$ in it and on the sides of its main component (Figure~\ref{fig:plane}).

\subsection{Results}

Write $a=\re c$ and put
\begin{equation}\label{eq:h}
 h(a)=\begin{cases}\tfrac12-a+4a^2 & (0\le a\le\tfrac14),\\[2pt] \tfrac12 & (\tfrac14\le a\le\tfrac12).\end{cases}
\end{equation}
Let $\Omega_-$ be the set of all $c$ with $\im c>0$, $0<a<1/2$ and $h(a)<|c|^2\le1$, and let
$\Omega=\Omega_-\cup\{1/\bar c:c\in\Omega_-\}$. A \emph{dendrite} is a locally connected continuum that contains no simple closed
curve. The \emph{universal dendrite of order four} is, up to homeomorphism, the only dendrite in which exactly four branches start at every branch point and
the branch points are dense in every arc~\cite{Charatonik,CharatonikDilks}.

\begin{mainresult}\label{thm:A}
The set $\Omega$ is a Jordan domain bounded by seven algebraic arcs, and the stable parameters with $\re c\ge0$ are exactly the
points of $\Omega$ and of its mirror image in the real axis. Let $c\in\Omega$. The three pieces $f_j(K_c)$ meet only
in the points~\eqref{eq:builtin}, and $K_c$ is homeomorphic to the universal dendrite of order four. If $c'\in\Omega$ as well,
then some quasiconformal homeomorphism of the plane carries $K_c$ onto $K_{c'}$ and every point to the point with the same address.
\end{mainresult}

The Sierpi\'nski triangle is the corner $e^{i\pi/3}$ of $\Omega$, and the angle of $\Omega$ at this corner is $240^\circ$. Thus two
thirds of all directions lead from the Sierpi\'nski triangle to dendrites. The boundary of $\Omega$ is described most easily for
$|c|\le1$, where it consists of the four arcs
\begin{equation}\label{eq:sides}
\begin{array}{llll}
 \alpha: & \re c=\tfrac12, & \tfrac12<|c|^2<1; \qquad & \beta:\quad |c|^2=\tfrac12,\quad \tfrac14<\re c<\tfrac12;\\[3pt]
 \gamma: & |c|^2=\tfrac12-a+4a^2, & 0<a<\tfrac14; & \delta:\quad \re c=0,\quad\ \tfrac12<|c|^2\le1,
\end{array}
\end{equation}
which we call \emph{sides}, and of the corners $i/\sqrt2$, $(1+i\sqrt7)/4$, $(1+i)/2$ and $e^{i\pi/3}$. The map $c\mapsto1/\bar c$ gives the rest of the boundary, and
$K_{1/\bar c}$ is a mirror image of $K_c$ up to scale (Section~\ref{sec:family}). So the following theorem also covers the images of the sides under this map.

\begin{mainresult}\label{thm:B}
\emph{(i)} If $c$ lies on $\alpha$, $\beta$ or $\gamma$, then the complement of $K_c$ has infinitely many bounded components, and all of
them are similar to each other. If $c$ lies on $\delta$, then $K_c$ is a dendrite, but the piece $f_0(K_c)$ shares a segment with
$f_1(K_c)$ and another one with $f_2(K_c)$.

\emph{(ii)} If $c$ lies on $\alpha$, then the identity is the only homeomorphism of $K_c$ onto itself, and $K_c$ is not
homeomorphic to $K_{c'}$ for any other $c'$ on $\alpha$.
\end{mainresult}

The homeomorphisms of the universal dendrite act transitively on its branch points~\cite{DuchesneMonod}. The Sierpi\'nski triangle has
six homeomorphisms onto itself, the symmetries of the triangle~\cite{BandtRetta}. So one can leave it by a small step into $\Omega$ and
arrive at a set with a very large group of homeomorphisms, or by a small step along $\alpha$ and arrive at a set with none
except the identity.

\begin{mainresult}\label{thm:C}
\emph{(i)} The stable set has exactly four components. They are $\Omega$, a Jordan domain $\Upsilon$ in the quadrant
$\re c<0<\im c$ that is bounded by eight algebraic arcs, and the mirror images of these two domains in the real axis.

\emph{(ii)} For $c\in\Omega$ and $c'\in\Upsilon$ the sets $K_c$ and $K_{c'}$ are homeomorphic, by a homeomorphism that preserves addresses, but
no homeomorphism of the plane carries $K_c$ onto $K_{c'}$.

\emph{(iii)} Every neighbourhood of a parameter that is not stable contains parameters $c$ with $f_u\circ f_v=f_v\circ f_u$ for two words
$u\ne v$ of the same length. For these $c$ the pieces of $K_c$ that belong to the different words $uv$ and $vu$ coincide.
\end{mainresult}

The region $\Omega$ was found in my thesis~\cite{Master}. There its four sides were described with the help of heptagons around the pieces, the sets
inside it were recognized as dendrites, and I conjectured that $\Omega$ and
its mirror image are the whole stable set. Theorem~\ref{thm:C} shows that there is one more domain in each half-plane. By numerical integration its area is
about one fortieth of the area of $\Omega$, and it is easy to overlook in a picture of the parameter plane such as Figure~\ref{fig:plane}. The proof of
Theorem~\ref{thm:A} given here is new. The heptagons of the thesis do not contain the pieces for all parameters in $\Omega$, and we replace them by a quadrilateral and a few linear functions. No computer is
needed. For the domain $\Upsilon$, and for the
assertion that nothing else has been missed, we rely on a finite computation with integers that is described in the appendix.

Part (iii) of Theorem~\ref{thm:C} has a well-known counterpart in complex dynamics. In a holomorphic family of rational maps,
the parameters at which the dynamics on the Julia set is not stable form the closure of the set of parameters with a neutral cycle
that does not persist~\cite{Lyubich,MSS}. There the stable
parameters are dense. Here they are not, and the stable set covers only about nine per cent of the annulus $1/2<|c|<2$.

For the sculpture our results have the following consequence. On the unit circle the parameter $e^{i\theta}$, $0<\theta<\pi$, is stable exactly for
$60^\circ<\theta<90^\circ$ and for
\begin{equation}\label{eq:window}
 \tfrac23<-\cos\theta<\xi,\qquad 4\xi^3+4\xi^2+2\xi=5,\quad \xi=0.7195\ldots,
\end{equation}
with endpoints approximately $131.81031^\circ$ and $136.01555^\circ$ (see Appendix~\ref{app:shape} for the second interval). All sections strictly between the two faces are thus the same dendrite. Up to
scale, one section is obtained from another by bending the tree in such a way that the length of every arc is preserved
(Proposition~\ref{prop:bend}). At one end infinitely many gaps close simultaneously and become the holes of the Sierpi\'nski triangle, and at the other end
branches are folded onto each other. If the film is continued beyond this second face, no parameter is stable until,
more than forty degrees later, the same tree reappears for about four degrees with all its joints
crossed (Section~\ref{sec:film}).

\subsection{Related work}

The sculpture grew out of a study of self-contacting symmetric fractal trees~\cite{MandelbrotFrame,Taylor,Early,NKS}, and the family~\eqref{eq:maps} out of the
theory of complex trees~\cite{Master,Preprint}, in which families of connected self-similar sets are obtained by prescribing which tips
of a tree coincide. In 2019 I printed further sculptures of this kind at ICERM, with the parameter moving along the sides of $\Omega$. I showed them in Toronto at the
Winter Meeting of the Canadian Mathematical Society, with a talk and a poster that described the piecewise smooth boundary of $\Omega$~\cite{CMS}. A short account of the
region, with three-dimensional stacks of the sets $K_c$ along three of its sides, was written in 2022 for the Bridges conference and presented at a conference on fractals
at Cornell University~\cite{Smooth}.

Both faces of the sculpture are well-known sets. The relatives of the Sierpi\'nski triangle are generated by three maps of ratio $1/2$ that carry
the unit square onto three of its quarters, and for $c=i$ the maps~\eqref{eq:maps} are of this kind. Their attractor is one of the symmetric
relatives shown in~\cite{TaylorBeauty}. Bandt and Mekhontsev~\cite{BandtMekhontsev} noted that neighbouring pieces of this set share intervals although it has no
holes. By Theorem~\ref{thm:B} the same is true on the whole side~$\delta$.

Parameter spaces of self-similar sets have been studied since the work of Barnsley and Harrington~\cite{BarnsleyHarrington} on pairs of
maps, see~\cite{Bandt,CKW}. There the question is for which parameters the set is connected. In a family studied by Barnsley and
Hardin~\cite{BarnsleyHardin} these parameters form a region with a piecewise smooth boundary. Bandt and Hung~\cite{BandtHung} asked the
same question for sets with $n$-fold rotational symmetry, among them the Sierpi\'nski triangle and the other Sierpi\'nski $n$-gons. Here
all sets are connected, and the question is finer.

Tyson and Wu~\cite{TysonWu} deform the Sierpi\'nski triangle by quasiconformal maps, through sets that keep
all its contacts. The projective and M\"obius deformations of De Leo~\cite{DeLeo}, see also~\cite{Interpolations}, keep them as well, and so do the
sets of Steemson and Williams~\cite{SteemsonWilliams}, which consist of three similar pieces, some of them reflected. In our
family the triangle is a boundary point at which contacts are lost. Broomhead, Montaldi and Sidorov~\cite{BMS} enlarge the three
pieces around their fixed points, so that they overlap, and for certain algebraic ratios the dimension of such gaskets is
known~\cite{BMS,Hare}. Self-similar dendrites that are generated by systems of polygons were studied
in~\cite{SamuelTetenovVaulin}, and their deformations in~\cite{DST}. According to~\cite{TYD} a finite graph determines the topology of a
self-similar dendrite with finite boundary.

Gaskets and dendrites also occur as Julia sets of rational maps. For the maps $z^2+\lambda/z$ and others of this type, Devaney, Moreno Rocha
and Siegmund~\cite{DRS} described generalized Sierpi\'nski gaskets and gave an algorithm that shows when two of them are not
homeomorphic. Relations between Julia sets and self-similar sets are studied in~\cite{ERS} and surveyed in~\cite{Silvestri}. For the
Sierpi\'nski triangle itself, Bandt and Retta~\cite{BandtRetta} proved that its topology determines its self-similar structure. The proof
of part (ii) of Theorem~\ref{thm:B} is in the same spirit.

Several statements of Section~\ref{sec:family} hold for much more general families of self-similar sets. The general theory, and a
family that contains both the Sierpi\'nski triangle and the Rauzy fractal, will be treated in separate papers.

Section~\ref{sec:family} collects general facts about the family. Theorem~\ref{thm:A} is proved in Section~\ref{sec:region} and
Theorem~\ref{thm:B} in Section~\ref{sec:sides}. Section~\ref{sec:sculpture} returns to the sculpture. Section~\ref{sec:second}
contains the proof of Theorem~\ref{thm:C}, apart from the computations, which are in the appendix. Some questions are collected in
Section~\ref{sec:questions}.
\section{General facts about the family}\label{sec:family}

We write $\Ann=\{c\in\C:1/2<|c|<2\}$ for the parameter space. When the parameter is fixed we write $K$ for $K_c$. For a word
$w$ of length $n$ we put $K_w=f_w(K)$, and we call the sets $K_w$ the \emph{pieces of level $n$}. Thus $K=K_0\cup K_1\cup K_2$. We write $w^\infty$ for the periodic sequence $www\cdots$.

\subsection{A chain of three pieces}

\begin{figure}[t]
\centering
\includegraphics[width=\textwidth]{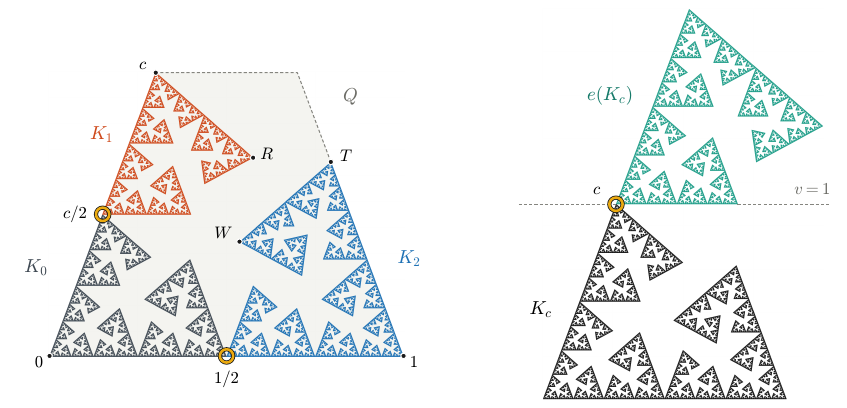}
\caption{Left, the set $K_c$ for $c=0.3+0.8i$ with its three pieces, the points used in Section~\ref{sec:region} and the quadrilateral $Q$. Right,
the sets $K_c$ and $e(K_c)$. The maps $f_2$ and $f_0$ carry this pair onto the pairs $K_2,K_0$ and $K_0,K_1$. Rings mark the contacts. In all pictures of
the sets the pieces are subdivided down to about $0.01$ mm.}
\label{fig:pieces}
\end{figure}

Put $e(y)=2c-cy$. A direct computation gives
\begin{equation}\label{eq:chain}
 f_0=f_2\circ e,\qquad f_1=f_0\circ e .
\end{equation}
The three pieces therefore form a chain $K_1,K_0,K_2$ in which each link is attached to the next in the same way. With
\begin{equation}\label{eq:E}
 E=K\cap e(K)\qquad\text{we have}\qquad K_0\cap K_1=f_0(E),\qquad K_0\cap K_2=f_2(E).
\end{equation}
The points $0=f_0(0)$, $c=f_1(0)$ and $1=f_2(0)$ belong to $K$. As $e(1)=c$, the point $c$ belongs to $E$, and it gives the two common points
in~\eqref{eq:builtin}. The right half of Figure~\ref{fig:pieces} shows $K$ and $e(K)$.

The segments from the origin satisfy
\begin{equation}\label{eq:segments}
 [0,1]=f_0([0,1])\cup f_2([0,c]),\qquad [0,c]=f_0([0,c])\cup f_1([0,1]).
\end{equation}
So $X=[0,1]\cup[0,c]$ is contained in $f_0(X)\cup f_1(X)\cup f_2(X)$. Iterating this inclusion we see that $X$ and all its images $f_w(X)$ lie
in $K$. Consider the finite graphs
\begin{equation}\label{eq:trees}
 X_n=\bigcup_{|w|=n}f_w(X),\qquad X_0\subset X_1\subset X_2\subset\cdots
\end{equation}
Each of them is connected because of~\eqref{eq:builtin}, and their union is dense in $K$.

In~\cite{Master,Preprint} the sets $K_c$ were introduced as the sets of tips of the complex trees with multipliers
$z$, $1/2$ and $1/(4z)$. Here $z=-c/2$, and for $c\ne-1$ a tip $x$ in the coordinate used there corresponds to the point $y$ with $x=2-(1+c)y/c$.

Complex conjugation carries $K_c$ onto $K_{\bar c}$ and preserves addresses. The map $\varphi(y)=\bar y/\bar c$ carries $K_c$ onto $K_{1/\bar c}$. It
conjugates $f_0$ to $f_0$ and the maps $f_1,f_2$ for $c$ to the maps $f_2,f_1$ for $1/\bar c$. For questions about contacts we may
therefore assume that $\im c\ge0$ and $|c|\le1$. We write $\Sym(c)=1/\bar c$.

\subsection{Contacts and stability}

A \emph{contact} of $K_c$ is a pair of addresses $\omega,\tau$ with different first digits and $\pi_c(\omega)=\pi_c(\tau)$. The contacts determine
all pairs of addresses of the same point, because $\pi_c(w\omega)=\pi_c(w\tau)$ is equivalent to
$\pi_c(\omega)=\pi_c(\tau)$. By~\eqref{eq:builtin} the two pairs
\begin{equation}\label{eq:addresses}
 010^\infty\sim120^\infty,\qquad 020^\infty\sim210^\infty
\end{equation}
are contacts for every $c$. We call them \emph{built-in}, and all other contacts \emph{extra}.

\begin{lemma}\label{lem:test}
The set $K$ has no extra contacts if and only if $E=\{c\}$ and $K_1\cap K_2=\varnothing$.
\end{lemma}

\begin{proof}
If $p\in E$ is different from $c$, then $f_0(p)$ is a point of $K_0\cap K_1$ different from $c/2$, and it gives an extra contact.
A point of $K_1\cap K_2$ gives an extra contact as well. Conversely suppose that $E=\{c\}$ and $K_1\cap K_2=\varnothing$, so that
$K_0\cap K_1=\{c/2\}$ and $K_0\cap K_2=\{1/2\}$. As $\frac12<|c|<2$, the points $0$, $1$ and $c$ are different from $c/2$ and $1/2$. So they lie in only one piece each, namely $K_0$, $K_2$ and $K_1$. Since
$0=f_0(0)$, $1=f_2(0)$ and $c=f_1(0)$, their only addresses are $0^\infty$, $20^\infty$ and $10^\infty$. The addresses of $c/2=f_0(c)=f_1(1)$ are therefore
$010^\infty$ and $120^\infty$, and those of $1/2=f_0(1)=f_2(c)$ are $020^\infty$ and $210^\infty$.
\end{proof}

For every address $\omega$ the point $\pi_c(\omega)$ is a holomorphic function of $c\in\Ann$, because it is the limit of the rational functions
$f_{\omega_1}\circ\cdots\circ f_{\omega_n}(0)$, which converge uniformly on compact subsets of $\Ann$.

\begin{lemma}\label{lem:stable}
Let $D\subset\Ann$ be a nonempty open set of parameters without extra contacts. Then every parameter in $D$ is stable, and no stable
parameter in $\Ann$ has extra contacts.
\end{lemma}

\begin{proof}
The first assertion is clear, since all parameters in $D$ have the same contacts. Suppose that $c_1$ is stable and that $\omega\sim\tau$ is an extra contact of $K_{c_1}$. Then
$\pi_c(\omega)-\pi_c(\tau)$ vanishes for all $c$ near $c_1$, hence for all $c\in\Ann$. This contradicts the choice of $D$.
\end{proof}

\begin{lemma}\label{lem:motion}
Let $D\subset\Ann$ be a Jordan domain of parameters without extra contacts, and let $c,c'\in D$. Then a quasiconformal homeomorphism of the
plane carries $K_c$ onto $K_{c'}$ and every point to the point with the same address.
\end{lemma}

\begin{proof}
Fix $c_0\in D$. As $K_{c_0}$ and $K_c$ have the same contacts, $\pi_{c_0}(\omega)\mapsto\pi_c(\omega)$ is a well-defined injective
map on $K_{c_0}$ for every $c\in D$, and it is holomorphic in $c$ for fixed $\omega$. Together with the constant motion of $\infty$ this is a holomorphic motion
of $K_{c_0}\cup\{\infty\}$ over $D$. By S\l odkowski's theorem~\cite{Slodkowski} it extends to a holomorphic motion $H_c$ of the
sphere, and all maps $H_c$ are quasiconformal. The homeomorphism $H_{c'}\circ H_c^{-1}$ has the desired properties.
\end{proof}

\subsection{Topology without extra contacts}

The \emph{order} of a point $x$ of a dendrite is the number of components that remain when $x$ is removed. These components are called the
\emph{branches} at $x$, and $x$ is a \emph{branch point} if its order is at least three.

\begin{proposition}\label{prop:dendrite}
Suppose that $K$ has no extra contacts. Then $K$ is a dendrite. Its branch points are the points $f_w(c/2)$ and $f_w(1/2)$ for all words
$w$. They have order four, and every arc in $K$ contains a dense set of them. Hence $K$ is homeomorphic to the universal dendrite of order four.
\end{proposition}

\begin{proof}
A connected self-similar set is a locally connected continuum~\cite{Hata}. Let $\Gamma\subset K$ be a simple closed curve. The sets
$K_1\setminus\{c/2\}$ and $(K_0\cup K_2)\setminus\{c/2\}$ are disjoint and closed in $K\setminus\{c/2\}$. Since $\Gamma\setminus\{c/2\}$ is connected, $\Gamma$ lies in $K_1$ or in $K_0\cup K_2$. The same argument with the point
$1/2$ shows that $\Gamma$ lies in one of the three pieces. Repeating the argument inside this piece we find $\Gamma$ in
pieces of arbitrarily small diameter, which is impossible. Hence $K$ is a dendrite.

For a word $w$ let $A_w$ be the set of all $p\in K$ such that $f_w(p)$ also belongs to a piece of the same level other than $K_w$. We claim
that $A_w\subset\{0,1,c\}$ and
\begin{equation}\label{eq:marks}
\begin{gathered}
 A_{w0}=\{1,c\}\cup(A_w\cap\{0\}),\\
 A_{w1}=\{1\}\cup\{0:c\in A_w\},\qquad
 A_{w2}=\{c\}\cup\{0:1\in A_w\}.
\end{gathered}
\end{equation}
For the empty word we have $A_w=\varnothing$. The points of $A_{wj}$ come from the contacts of $K_{wj}$ with the other two pieces in
$K_w$, which are $f_0(1)$, $f_0(c)$, $f_1(1)$ and $f_2(c)$, and from the points of $f_w(A_w)$ that lie in $K_{wj}$. As $0$, $c$ and $1$ lie only in $K_0$, $K_1$ and $K_2$ and are the images of $0$ under $f_0$, $f_1$ and $f_2$, formula~\eqref{eq:marks} follows by induction.

Let $x\in K$ be a point with only one address $\omega$, and consider finitely many branches at $x$. If $w$ is a sufficiently long prefix of $\omega$, then all of them leave $K_w$. They do so through points of
$f_w(A_w)$, and different branches use different points. So there are at most three branches at $x$, and if there are three, then $A_w$ has three elements for all long prefixes $w$. In this case~\eqref{eq:marks} shows that all digits of $\omega$ from some place on
are $0$, and that $x=f_w(0)$ with $0\in A_w$. But then $x$ belongs to two pieces of the same level and has two
addresses, a contradiction. Hence $x$ has order at most two. In particular $0$ has order two in $K$. Indeed $c$ is not a positive number, since otherwise $f_1([0,1])=[c/2,c]$ and $f_2([0,c])=[1/2,1]$ would meet. So $[0,1]$ and $[0,c]$ have only $0$ in common, and they lie in different branches at $0$, because the dendrite $K$ contains only one arc from $1$ to $c$. The same is true for $1=f_2(0)$ and $c=f_1(0)$.

The points with two addresses are the points $f_w(c/2)$ and $f_w(1/2)$, since after their common beginning $w$ the two addresses form one of the contacts~\eqref{eq:addresses}. We first show that $c/2=f_0(c)=f_1(1)$ has order four in $K$. The sets $K_1$ and $K_0\cup K_2$ have only this point in common. In $K_1=f_1(K)$ it has order two, because $1$ has order two in $K$. In $K_0=f_0(K)$ it has order two, because $c$ has order two in $K$, and the same is true in $K_0\cup K_2$, because $K_2$ is attached to $K_0$ at the other point $1/2$. So $K\setminus\{c/2\}$ has four components. In the same way $1/2=f_0(1)=f_2(c)$ has order four.

Now let $z=f_w(c/2)$ or $z=f_w(1/2)$ for some word $w$. It has order four in $K_w$. As $A_w\subset\{0,1,c\}$ contains neither $c/2$ nor $1/2$, the point $z$ lies in no other piece of level $|w|$, and $K_w$ is a neighbourhood of $z$ in $K$. Every component of $K\setminus\{z\}$ has $z$ in its closure, so it meets $K_w$. Two components of $K_w\setminus\{z\}$ lie in different components of $K\setminus\{z\}$, because the arc in $K$ between two points of $K_w$ lies in $K_w$. Hence $z$ has order four in $K$.

Finally let $A\subset K$ be an arc, and let $n$ be so large that no piece of level $n$ contains $A$. The pieces of level $n$ cover $A$ by finitely many closed sets. As $A$ is connected, two of these sets have a common point in $A$. It has two addresses, so it is a branch point. The same holds for every subarc of $A$, so the branch points are dense in $A$. By a theorem of Charatonik and Dilks~\cite{CharatonikDilks} a dendrite in which all branch points have order four and are dense in every arc is homeomorphic to the universal dendrite of order four.
\end{proof}

\subsection{Coincidences of pieces}

\begin{proposition}\label{prop:overlaps}
Suppose that some parameter in $\Ann$ has no extra contacts. If $c_0\in\Ann$ has an extra contact, then every neighbourhood of
$c_0$ contains a parameter $c$ with $f_u\circ f_v=f_v\circ f_u$ for two words $u\ne v$ of the same length.
\end{proposition}

\begin{proof}
Let $\omega\sim\tau$ be an extra contact of $K_{c_0}$. The function $F(c)=\pi_c(\omega)-\pi_c(\tau)$ is holomorphic on $\Ann$. It vanishes at $c_0$
but not identically. Let $u$ and $v$ be the prefixes of length $n$ of $\omega$ and $\tau$. The functions
$F_n(c)=\pi_c(u^\infty)-\pi_c(v^\infty)$ converge to $F$ uniformly on compact subsets of $\Ann$. By Hurwitz' theorem $F_n$ has a zero $c_n$ for all large $n$, and $c_n\to c_0$. For the parameter
$c_n$ the maps $f_u$ and $f_v$ have the same fixed point. Two similarities $y\mapsto p+r(y-p)$ and $y\mapsto p+r'(y-p)$ commute. The words
$u$ and $v$ differ in the first digit.
\end{proof}

Here $uv$ and $vu$ are two different words of the same length, and $K_{uv}=K_{vu}$. When this happens the open set condition fails, because it would give a nonempty open set with disjoint images under $f_{uv}$ and $f_{vu}$.
\section{The region \texorpdfstring{$\Omega$}{Omega}}\label{sec:region}

In this section $c=a+ib$ with $a\ge0$ and $b>0$, and $s=|c|^2\le1$. We also write $x=a/s$.

\subsection{Coordinates}

Every complex number is $y=u+vc$ with real $u$ and $v$. In Sections~\ref{sec:region} and~\ref{sec:sides} the letters $u$, $v$ and $\tau$ do not stand for words and addresses.
We regard $u$ and $v$ as linear functions of $y$ and add a third one,
\[
 m(y)=v(cy)=u+2av .
\]
This formula follows from $c^2=2ac-s$. Table~\ref{tab:maps} shows the compositions of $u$, $v$ and $m$ with the four maps. For example, $m\circ f_2=1-v/2$.
All entries follow from $c^2=2ac-s$ and $1/c=(2a-c)/s$.

\begin{table}[b]
\tbl{The compositions of the functions $u$, $v$, $m$ with the maps $f_0$, $f_1$, $f_2$ and $e(y)=2c-cy$.}
{\begin{tabular}{@{}cccc@{}}\toprule
$g$ & $u\circ g$ & $v\circ g$ & $m\circ g$\\ \midrule
$f_0$ & $u/2$ & $v/2$ & $m/2$\\[2pt]
$f_1$ & $sv/2$ & $1-m/2$ & $2a-au+(s/2-2a^2)v$\\[2pt]
$f_2$ & $1-v/2-xu$ & $u/(2s)$ & $1-v/2$\\[2pt]
$e$ & $sv$ & $2-m$ & $4a-2au+(s-4a^2)v$\\ \bottomrule
\end{tabular}}
\label{tab:maps}
\end{table}

We write points as pairs $(u,v)$. In addition to $0=(0,0)$, $1=(1,0)$ and $c=(0,1)$ we use
\begin{equation}\label{eq:points}
 T=f_2(1)=\Bigl(1-x,\frac1{2s}\Bigr),\qquad W=f_2(T),\qquad R=f_1(c)=\Bigl(\frac s2,1-a\Bigr).
\end{equation}
Since $[0,1]$ and $[0,c]$ lie in $K$, so do their images
\begin{equation}\label{eq:moresegments}
 [1,T]=f_2([0,1]),\qquad [T,W]=f_2([1,T]),\qquad [c,R]=f_1([0,c]).
\end{equation}
From $e(f_2(y))=c+y/2$ we get
\begin{equation}\label{eq:upper}
 e([1,T])=[c,c+\tfrac12]\subset e(K),\qquad e([T,W])=[c+\tfrac12,c+\tfrac12T]\subset e(K).
\end{equation}
We enclose $K$ in a polygon. Put
\[
 \tau=\max\Bigl\{1,\frac1{2s}\Bigr\},\qquad Q=\{u\ge0,\ 0\le v\le\tau,\ m\le1\}.
\]
For $0\le a\le1/2$ and $h(a)\le s\le1$ this is a quadrilateral with two horizontal sides, or a triangle if $a=1/2$ (Figure~\ref{fig:pieces}). On $Q$ we have $0\le u\le1$ and $0\le m\le1$.

For the function $h$ in~\eqref{eq:h} and $0\le a\le1/4$ we note that
\begin{equation}\label{eq:hbounds}
 h(a)-2a=4(\tfrac14-a)(\tfrac12-a),\quad h(a)-8a^2=4(\tfrac14-a)(\tfrac12+a),\quad h(a)-\tfrac7{16}=4(a-\tfrac18)^2 .
\end{equation}
So if $h(a)\le s\le1/2$ and $a\le1/4$, then
\begin{equation}\label{eq:small}
 \tfrac7{16}\le s\le\tfrac12,\qquad x\le\tfrac12,\qquad 8a^2\le s,\qquad \tau=\frac1{2s}\le\tfrac87 .
\end{equation}

\begin{lemma}\label{lem:Q}
Let $0\le a\le1/2$ and $h(a)\le s\le1$. Then $K\subset Q$. If $s\le1/2$ and $a\le1/4$, then $u\ge5/28$ on $K_2$.
\end{lemma}

\begin{proof}
It suffices to prove that $f_j(Q)\subset Q$ for $j=0,1,2$. For $j=0$ this is clear. On $f_1(Q)$ we have $u\ge0$ and
$1/2\le v\le1$, because $u\circ f_1=sv/2$ and $v\circ f_1=1-m/2$. Moreover $m\le2a+\max\{0,\,s/2-2a^2\}\,\tau$, where on the right-hand side $2a\le1$. If $\tau=1$, then
$2a+s/2-2a^2\le1$ is equivalent to $s\le1+(1-2a)^2$. If $\tau=1/(2s)$, then $s\le 1/2$ and either $a\le1/4$, in which case
$2a+(s/2-2a^2)\tau=2a+1/4-a^2/s\le3/4$, or $s=1/2$ and $\tau=1$.

On $f_2(Q)$ we have $0\le v\le1/(2s)\le\tau$ and $m\le1$, because $v\circ f_2=u/(2s)$ and $m\circ f_2=1-v/2$. It remains to consider $u\circ f_2=1-v/2-xu$, which in terms of $m$ and $v$ is
$1-xm-(\frac12-2ax)v$. We have $x\le1$, because $h(a)\ge a$. So this is at least $1-x\ge0$ if $2ax\ge1/2$. Otherwise it is at least $1-x-(\frac12-2ax)\tau$. For $\tau=1$ this is
$\frac12-x+2ax=(s-2a+4a^2)/(2s)$, which is positive since $s\ge\frac12$ and $4a^2-2a+\frac12>0$. For $s\le1/2$ and $a\le1/4$ it is
$1-x+x^2-1/(4s)\ge\frac34-\frac47=\frac5{28}$ by~\eqref{eq:small}.
\end{proof}

\subsection{The junctions}

The line through $T$ and $W$ plays a special role. It is the zero set of
\begin{equation}\label{eq:Lambda}
 \Lambda(y)=4au-(2s-8a^2)v-(4a-1),\qquad\text{for which}\qquad \Lambda\circ f_2=1-m .
\end{equation}
So Lemma~\ref{lem:Q} gives $\Lambda\ge0$ on $K_2$ for $0\le a\le1/2$ and $h(a)\le s\le1$.

\begin{lemma}\label{lem:E}
Let $0<a\le1/2$ and $h(a)\le s\le1$.
\begin{enumerate}
\item[(i)] If $s>1/2$, or if $a\le1/4$ and $s>h(a)$, then $E=\{c\}$.
\item[(ii)] If $s=1/2$ and $1/4<a$, then $E=\{c,T\}$, and $T=c+1-2a$.
\item[(iii)] If $s=h(a)$ and $a<1/4$, then $E=\{c,c+\frac12\}$.
\end{enumerate}
\end{lemma}

\begin{proof}
On $e(K)$ we have $v\ge1$, because $v\circ e=2-m$. On $K_0$ we have $v\le\tau/2<1$. On $K_1$ we have $v\le1$, because $v\circ f_1=1-m/2$, with equality only at
$f_1(0)=c$. A point of $E$ different from $c$ must therefore lie in $K_2$, where $v\le1/(2s)$, because $v\circ f_2=u/(2s)$. If
$s>1/2$, there is no such point. If $s=1/2$, it must be the image under $f_2$ of a point of $K$ with $u=1$, and the only such point is $1$, because $m\le1$ and $a>0$. So the only candidate is
$T=f_2(1)=(1-2a,1)$. It belongs to $e(K)$ if $1-2a\le1/2$, by~\eqref{eq:upper}. This proves (ii) and the first case of (i).

Now let $a\le1/4$ and $h(a)\le s\le1/2$, and let $p\in E\setminus\{c\}$. Then $p\in K_2$, so that $\Lambda(p)\ge0$. Write $p=e(y)$ with $y\in K$. Then
$m(y)=2-v(p)\ge2-1/(2s)\ge6/7$. On $K_0$ we have $m\le1/2$, and on $K_1$ we have $m\le3/4$ by the proof of Lemma~\ref{lem:Q}. Thus $y=f_2(y')$ with
$y'\in K$, and $p=c+y'/2$. If $y'=(u',v')$, then
\begin{equation}\label{eq:LambdaE}
 \Lambda\bigl(c+\tfrac12y'\bigr)=-2\bigl(s-h(a)\bigr)-2a(1-u')-(s-4a^2)v' .
\end{equation}
All three terms are at most $0$, and $s>4a^2$. So $\Lambda(p)\ge0$ implies $s=h(a)$, $u'=1$ and $v'=0$, that is, $p=c+1/2$. This proves (i). Conversely let $s=h(a)$. A
computation gives
\begin{equation}\label{eq:gammapoint}
 c+\tfrac12=T+t(W-T),\qquad t=2s(1-4a)\in(0,1).
\end{equation}
So $c+1/2$ belongs to $[T,W]\subset K$, and it equals $e(T)\in e(K)$. This proves (iii).
\end{proof}

\subsection{The outer pieces}

\begin{lemma}\label{lem:outer}
Let $0\le a\le1/2$ and $h(a)\le s\le1$.
\begin{enumerate}
\item[(i)] If $a<1/2$ and $(a,s)\ne(\frac14,\frac12)$, then $K_1\cap K_2=\varnothing$.
\item[(ii)] If $a=1/2$ and $s>1/2$, then $K_1\cap K_2=\{R\}$, and $R=T+t(W-T)$ with $t=2s(1-s)$.
\end{enumerate}
\end{lemma}

\begin{proof}
\emph{First case: $a\ge1/4$.} Then $s\ge1/2$. The function $\Lambda\circ f_1$ is affine, and at the vertices $0$, $1$, $(1-2a,1)$ and $c$ of $Q$ it takes the values
\[
\begin{aligned}
 &-(2s-1)-4a(1-2a), &\qquad &(1-2a)^2-s,\\
 &-(1-2a)(s-1+2a), & &-(1-2a)\bigl(2s-1+2a(1-2a)\bigr).
\end{aligned}
\]
If $a<1/2$ and $(a,s)\ne(\frac14,\frac12)$, all of them are negative. So $\Lambda<0$ on $K_1$, while $\Lambda\ge0$ on $K_2$. If $a=1/2$ and
$s>1/2$, then $Q$ is the triangle with vertices $0,1,c$, and $\Lambda\circ f_1$ is negative except at $c$, where it is zero. Hence $K_1\cap K_2\subset\{R\}$. The formula in (ii) is verified by substitution, and it shows that $R\in[T,W]\subset K_2$.

\emph{Second case: $a<1/4$ and $s>1/2$.} On $K_1$ we have $u\le s/2$ and $v\ge1/2$, because $u\circ f_1=sv/2$ and $v\circ f_1=1-m/2$. On $K_{20}$ and $K_{21}$ we have $v<1/2$, because
$v\circ f_{20}=u/(4s)$ and $v\circ f_{21}=v/4$. So $K_1$ can only meet $K_{22}$. As $s\ge4a^2$, we have on $K$
\[
 u\circ f_{22}=1-x+\frac x2\,v-\frac{s-4a^2}{4s^2}\,u\ \ge\ 1-x-\frac{s-4a^2}{4s^2}=u(W),
\]
and $4s^2(u(W)-s/2)=(2a-s)^2+s(1-s)(2s-1)>0$. Hence $K_1\cap K_2=\varnothing$.

\emph{Third case: $a<1/4$ and $s\le1/2$.} Now~\eqref{eq:small} holds. We compare the pieces $K_{10}$, $K_{12}$ and $K_{11}$ with $K_2$. On $K_{10}$ we have
$u\le1/8$, because $u\circ f_{10}=sv/4$, whereas $u\ge5/28$ on $K_2$ by Lemma~\ref{lem:Q}. On $K_{12}$ we have $m\le a+1/4$, because $m\circ f_{12}=a+m/4$, whereas
$m\ge1-1/(4s)$ on $K_2$, because $m\circ f_2=1-v/2$. The second bound is larger, since
\begin{equation}\label{eq:K12}
 s(3-4a)\ge h(a)(3-4a)=1+\tfrac12(1-4a)^2(1-2a)>1 .
\end{equation}

For $K_{11}$ we note that $u\le1/4$ and $v\ge1/2$ on $K_1$. On $K_{20}$ we have $u>1/4$, because $u\circ f_{20}=1-\frac x2m-(\frac14-ax)v$ is on $K$ at least
$1-\frac x2+\frac{x^2}2-\frac1{8s}\ge\frac78-\frac27$. On $K_{21}$ we have $v<1/2$, because $v\circ f_{21}=v/4\le1/(8s)$. So only
$K_{22}$ remains. Let $G=u-2av$. A computation gives on $K$
\[
\begin{aligned}
 G\circ f_{11}&=G(R)-\bigl(\tfrac s4+a^2\bigr)u-2a^3v\ \le\ G(R),\\
 G\circ f_{22}&=G(W)+xv+\frac{s-8a^2}{4s^2}(1-u)\ \ge\ G(W),
\end{aligned}
\]
and we have to compare the two constants. We find
\begin{equation}\label{eq:quadratic}
 4s^2\bigl(G(W)-G(R)\bigr)=8(1-s^2)a^2-8s(1-s)a+s(4s-1-2s^2).
\end{equation}
As a polynomial in $a$ the right-hand side has the discriminant $32s(1-s)(1-s-4s^2+2s^3)$. The last factor decreases on $[0,1]$ and equals $-73/2048$ at
$s=7/16$. So the discriminant is negative, the right-hand side of~\eqref{eq:quadratic} is positive, and $K_{11}\cap K_{22}=\varnothing$.
\end{proof}

\subsection{Outside the region}

\begin{lemma}\label{lem:outside}
Let $a\ge0$, $b>0$ and $s\le1$. If $a=0$, or $a\ge1/2$, or $s\le h(a)$, then $K$ has an extra contact. If $c\in\Ann$ is real, then $K$ has an extra contact as well.
\end{lemma}

\begin{proof}
We show that $E$ contains a point different from $c$ or that $K_1\cap K_2\ne\varnothing$, and use Lemma~\ref{lem:test}.

If $a=0$, then $R=c+s/2$ and $[c,R]\subset[c,c+\frac12]\subset e(K)$. So $[c,R]\subset E$.

Let $0<a<1/4$ and $s\le h(a)$. The function $\Lambda$ vanishes on $[T,W]$. At the end points of the segment $[c+\frac12,c+\frac12T]\subset e(K)$ it takes the values
$2(h(a)-s)\ge0$ and $-\frac12(4s-1)-2a(1-4a)<0$. On the other hand, $m$ has the constant value $2a+\frac12$ on this segment, and
$m(T)=1>2a+\frac12>1-\frac1{4s}=m(W)$, where the last inequality holds because $s(2-8a)<1$. So the segments meet. Their common point is not $c$, because $m(c)=2a$.

Let $1/4\le a\le1/2$ and $s\le1/2$. The point $(1-2a,1)=1+2s(T-1)$ lies in $[1,T]\subset K$ and in $[c,c+\frac12]\subset e(K)$. If $a<1/2$, it is different from $c$. If $a=1/2$, it is $c$, and $c$ belongs to $K_1\cap K_2$.

If $a=1/2$ and $s>1/2$, then $R\in K_1\cap K_2$ by Lemma~\ref{lem:outer}.

Let $a>1/2$ and $k=4a^2-4as+2s^2-s$. If $k\ge0$, then $[c,R]\subset K_1$ and $[1,T]\subset K_2$ have the common point
\[
 c+\frac{4a-2}{4a^2-s}\,(R-c)=1+\frac{2s(2a-s)}{4a^2-s}\,(T-1).
\]
Both quotients lie in $[0,1]$, since $4a^2-s-(4a-2)=(2a-1)^2+1-s$ and $4a^2-s-2s(2a-s)=k$. If $k<0$, we claim that $[c,R]$ crosses $[T,W]$. Put $p=2a-1$ and
$r=2s+1-4a$. Then $0<p<1$, as $a^2<s\le1$, and $2k=2p^2+2pr+r^2-r$. Moreover
$k=(2a-s)^2-s(1-s)<0$ implies $2a-s<1/2$, that is, $r>0$. Hence $r>2p^2$. The line through $T$ and $W$ separates $c$ and $R$, because
\[
 \Lambda(c)=2p^2-r<0,\qquad \Lambda(R)=p(p+r-p^2)>0 .
\]
The line through $c$ and $R$ is the zero set of $N=2au+s(v-1)$, and it separates $T$ and $W$, because
\[
 N(T)=-\frac k{2s}>0,\qquad N(W)=-\frac{2p^3+6p^2r+4pr^2+2pr+r^3+r}{8s^2}<0 .
\]

Finally let $c$ be real. Then $K\subset\R$ has positive length, since it contains $[0,1]$. If it had no extra contacts, the length of $K$ would be the sum of the lengths of its
pieces, and $1=\frac12+\frac{|c|}2+\frac1{2|c|}\ge\frac32$.
\end{proof}

\begin{proof}[Proof of Theorem~\ref{thm:A}]
By Lemmas~\ref{lem:E}, \ref{lem:outer} and~\ref{lem:outside} together with Lemma~\ref{lem:test}, the parameters with $a\ge0$, $b>0$ and $s\le1$ that have no extra
contacts are exactly the points of $\Omega_-$. The map $\varphi$ of Section~\ref{sec:family} exchanges the digits $1$ and $2$. So $c$ and $\Sym(c)$ have extra contacts at the same time, and $\Sym$ preserves the
sign of $\re c$. Hence $\Omega$ and its mirror image contain all parameters with $\re c\ge0$ and without extra contacts.

Since $h(a)>a^2$, the pair $(a,s)$ determines a point $c$ with $\im c>0$ for $0\le a\le1/2$ and $h(a)\le s\le1$. The closure of $\Omega_-$ is therefore a closed disc. It is bounded by the arcs $\alpha,\beta,\gamma,\delta$ with their end points and by the arc
$|c|=1$, $0\le a\le1/2$, which $\Sym$ leaves pointwise fixed. So $\Omega$ is the interior of the union of two closed discs with a common boundary arc, and it is a Jordan domain. Its boundary consists of
$\alpha,\beta,\gamma$, their images under $\Sym$ and one segment of the imaginary axis, with their end points. This segment is mapped onto itself by $\Sym$. The seven arcs
are algebraic. By Lemma~\ref{lem:stable} the parameters in $\Omega$ are stable, and a stable parameter with $\re c\ge0$ belongs to $\Omega$ or to its mirror image. The other assertions follow from
Proposition~\ref{prop:dendrite} and Lemma~\ref{lem:motion}.
\end{proof}

At $c=e^{i\pi/3}$ the line $\re c=1/2$ meets its image under $\Sym$, the circle $|c-1|=1$. Seen from this point, the side on the line leads downwards and the side on the circle leads to the right, in the
direction $30^\circ$ above the horizontal. The angle of $\Omega$ at this point contains the direction to the left, and it is $240^\circ$.
\section{The sides}\label{sec:sides}

In this section $c$ lies on one of the sides $\alpha,\beta,\gamma,\delta$, and we keep the notation of Section~\ref{sec:region}. For every $t\in[0,1]$ there is a sequence $\eta(t)$ that is an address of $t$ in $K_c$ for all $c$.
This follows from~\eqref{eq:segments}, because $f_0(t)=t/2$, $f_2(tc)=1-t/2$, $f_0(tc)=(t/2)c$ and $f_1(t)=(1-t/2)c$ for $0\le t\le1$. The sequence is unique unless $t$ is a dyadic
rational strictly between $0$ and $1$. In this case there are two, and the statements below hold for both.

\subsection{The extra contacts}

\begin{table}[b]
\tbl{The extra contacts on the four sides. The number $t$ is strictly monotonic along each side.}
{\begin{tabular}{@{}clll@{}}\toprule
side & $E$ & extra contacts & $t$\\ \midrule
$\alpha$ & $\{c\}$ & $110^\infty\sim22\,\eta(t)$ & $2s(1-s)$\\[2pt]
$\beta$ & $\{c,T\}$ & $0220^\infty\sim12\,\eta(t)$, \ $2220^\infty\sim02\,\eta(t)$ & $2-4a$\\[2pt]
$\gamma$ & $\{c,c+\frac12\}$ & $1220^\infty\sim022\,\eta(t)$, \ $0220^\infty\sim222\,\eta(t)$ & $2s(1-4a)$\\[2pt]
$\delta$ & $[c,R]$ & those of the points of $(\frac c2,f_0(R)]$ and $(\frac12,f_2(R)]$, with & \\
 & & $0110^\infty\sim12\,\eta(t)$ and $2110^\infty\sim02\,\eta(t)$ at the end points & $s$\\ \bottomrule
\end{tabular}}
\label{tab:contacts}
\end{table}

\begin{figure}[t]
\centering
\includegraphics[width=\textwidth]{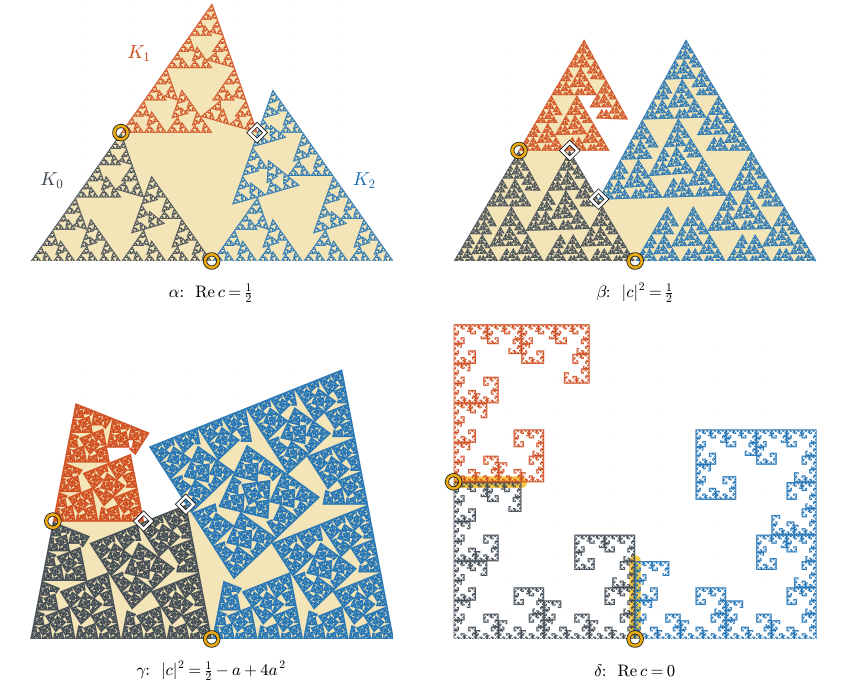}
\caption{One set for each side, with $K_0$ in dark grey, $K_1$ in red and $K_2$ in blue: $\alpha$ with $|c|^2=\frac34$, $\beta$ with $a=0.36$, $\gamma$ with $a=\frac18$, $\delta$ with $|c|^2=\frac34$. Rings show the built-in contacts and diamonds
the extra ones. The bounded components of the complement are shaded. On $\delta$ the pieces share the two highlighted segments.}
\label{fig:sides}
\end{figure}

Figure~\ref{fig:sides} shows one set for each side.

\begin{proposition}\label{prop:contacts}
On the sides $\alpha,\beta,\gamma,\delta$ the set $E$ and the extra contacts are those of Table~\ref{tab:contacts}. Two different parameters on the same side have
different contacts.
\end{proposition}

\begin{proof}
On $\alpha$ we have $E=\{c\}$ and $K_1\cap K_2=\{R\}$ by Lemmas~\ref{lem:E} and~\ref{lem:outer}. Here $R=f_{11}(0)=f_{22}(t)$ with $t=2s(1-s)$, since
$T+t(W-T)=f_2(1+t(T-1))=f_{22}(t)$. On the other sides $K_1\cap K_2=\varnothing$ by Lemma~\ref{lem:outer}, and all extra contacts come from $E$ by~\eqref{eq:E}.
If $p=e(y)$ is a point of $E$, then $f_0(p)=f_1(y)$ and $f_2(p)=f_0(y)$ by~\eqref{eq:chain}.

On $\beta$ the point $T=f_{22}(0)$ of $E$ equals $c+t/2=e(f_2(t))$ with $t=2-4a$. On $\gamma$ the point $c+1/2$ of $E$ equals
$f_{22}(t)$ with $t=2s(1-4a)$ by~\eqref{eq:gammapoint}, and it is $e(T)=e(f_{22}(0))$. This gives the first three rows of the table.

We have to make sure that the points $0$, $1$, $c$, $T$, $c+\frac12$, $f_2(t)$ and $t$ that occur here have no other addresses. The common points of two pieces are the points of $f_0(E)$, $f_2(E)$ and $K_1\cap K_2$. None of the first six points is among them, as one sees from their coordinates, so each of these six points lies in only one piece. For $t$ we note that
$K_1$ does not meet $[0,1]$, since $v\ge1/2$ on $K_1$, and that $K_2$ does not meet $[0,c]$, since $x<1$ and therefore $u>0$ on $K_2$ by the proof of Lemma~\ref{lem:Q}. Moreover $1/2$ is the only common point of $K_0$ and $K_2$ with $v=0$, and $c/2$ is the
only common point of $K_0$ and $K_1$ with $u=0$. So the addresses of the points of $[0,1]$ and $[0,c]$ are those that come from~\eqref{eq:segments}.

On $\delta$ we have $m=u$, $x=0$ and $\tau=1$. As in the proof of Lemma~\ref{lem:E}, a point of $E$ satisfies $v=1$ and lies in $K_1$, and it is $f_1(y)$ with $y\in K$ and
$u(y)=0$. We have $u>0$ on $K_2$, because $u\circ f_2=1-v/2$, and $v\ge1/2$ on $K_1$. So the compact sets $A=K\cap\{u=0\}$ and $B=K\cap\{v=0\}$ satisfy $A=f_0(A)\cup f_1(B)$ and $B=f_0(B)\cup f_2(A)$. By~\eqref{eq:segments} the sets $[0,c]$ and $[0,1]$ satisfy the same equations, and the solution in nonempty compact sets is unique. Thus $A=[0,c]$, and $E\subset f_1([0,c])=[c,R]$ with
$R=c+s/2$. Conversely $[c,R]\subset E$ by the proof of Lemma~\ref{lem:outside}. The end point $R=f_{11}(0)$ equals $e(f_2(s))$.

The number $t$ is strictly monotonic along each side. For $\gamma$ this follows from $t=(1-2a+8a^2)(1-4a)$, whose derivative $-6+32a-96a^2$ is negative. If two parameters on a side had the same
contacts, then $\eta(t)$ and $\eta(t')$ would be addresses of the same point for $t\ne t'$, which is impossible.
\end{proof}

\subsection{Holes}

We call the bounded components of the complement of a compact set its \emph{holes}. A \emph{continuum without holes} is a plane continuum with connected
complement. We use the following fact. If $A$ and $B$ are plane continua without holes and $A\cap B$ consists of $k\ge1$ points, then $A\cup B$ has exactly $k-1$
holes. This follows from the Mayer--Vietoris sequence and Alexander duality.

On the sides $\alpha,\beta,\gamma$ we enclose $K$ in a polygon $P$ with vertices
\[
 \alpha:\ 0,1,c;\qquad \beta:\ 0,1,T,c;\qquad \gamma:\ 0,1,T,c+\tfrac12,c .
\]
On $\alpha$ and $\beta$ this is $P=Q$. On $\gamma$ the pentagon $P$ is the union of $Q\cap\{v\le1\}$ and the triangle $Q\cap\{v\ge1,\Lambda\ge0\}$, and it contains
$K$ because the points of $K$ with $v>1$ lie in $K_2$. By~\eqref{eq:moresegments} and~\eqref{eq:gammapoint} the boundary of $P$ lies in $K$ except for one open segment $I$, namely
\[
 \alpha:\ I=(T,c);\qquad \beta:\ I=(T,c);\qquad \gamma:\ I=(c+\tfrac12,c) .
\]
On $\beta$ and $\gamma$ we have $I\cap K=\varnothing$. Indeed $v<1$ on $K_0$, and $c$ is the only point of $K_1$ with $v=1$. On $\beta$ the only point of $K_2$ with $v=1$ is $T$. On $\gamma$ we have $\Lambda\ge0$ on $K_2$, and $\Lambda=4a(u-\frac12)$ on the line $v=1$.

\begin{lemma}\label{lem:polygon}
On $\alpha$ we have $P\cap e(P)=\{c\}$, and on $\beta$ and $\gamma$ the set $P\cap e(P)$ is the closure of $I$.
\end{lemma}

\begin{proof}
On $e(P)$ we have $v\ge1$, because $v\circ e=2-m$. On $\alpha$ the only point of $P$ with $v\ge1$ is $c=e(1)$. On $\beta$ and $\gamma$ the points of $P$ with $m=1$ form the segment $[1,T]$, and so $e(P)\cap\{v=1\}=e([1,T])=[c,c+\frac12]$. On $\beta$ the points of $P$ with $v\ge1$ form the
segment $[c,T]$, which is shorter than $1/2$. On $\gamma$ we have $P\cap\{v=1\}\cap e(P)=[c,c+\frac12]$, and it remains to show that $P\cap e(P)$ has no points with $v>1$. A short computation gives
\begin{equation}\label{eq:we}
 m(e(y))=2a+\tfrac12-\tfrac12\Lambda(y).
\end{equation}
Let $z=e(y)$ with $y\in P$ and $1<v(z)\le\tau$. At the vertices $0$, $1$, $T$, $c+\frac12$, $c$ of $P$ the function $\Lambda$ takes the values $1-4a$, $1$, $0$, $0$, $-2a$. So the part of $P$ with $\Lambda<0$ is a triangle with vertices $c$, $c+\frac12$ and a point of $[0,c]$, and there
$m\le m(c+\frac12)=2a+\frac12$. By~\eqref{eq:K12} this is less than $2-\tau$, whereas $m(y)=2-v(z)\ge2-\tau$. Hence $\Lambda(y)\ge0$, and $m(z)\le2a+\frac12$ by~\eqref{eq:we}. But a point of $P$ with $v>1$ lies in the triangle
with vertices $c+\frac12$, $T$ and $(1-2a,1)$, where $m>2a+\frac12$ except at $c+\frac12$.
\end{proof}

By~\eqref{eq:chain} we have $f_0(P)\cap f_1(P)=f_0(P\cap e(P))$ and $f_0(P)\cap f_2(P)=f_2(P\cap e(P))$. The lemma shows that these sets
lie in the boundaries of the polygons $f_j(P)$. Hence
\begin{equation}\label{eq:interiors}
 K_i\cap\inter f_j(P)=\varnothing\qquad\text{for }i\ne j\text{ and }\{i,j\}\ne\{1,2\}.
\end{equation}

\begin{proposition}\label{prop:holes}
Let $c$ lie on $\alpha$, $\beta$ or $\gamma$. Then $K$ has infinitely many holes, and they are similar to each other. More precisely, there is an open set $H$ such that the holes of $K$ are the sets $f_w(H)$, where $w$ runs through all words
if $c\in\alpha$, and through all words with last digit $0$ or $2$ if $c\in\beta\cup\gamma$.
\end{proposition}

\begin{proof}
\emph{Holes of the pieces.} Every hole of $K_j$ is a hole of $K$. Indeed, it lies in $\inter f_j(P)$, and by~\eqref{eq:interiors} it remains to show that $K_1$ does not meet the holes of $K_2$ and vice versa. On $\alpha$ this holds because
the triangles $f_1(P)$ and $f_2(P)$ are separated by the line $\Lambda=0$. On $\beta$ and $\gamma$ the connected set $K_1$ is disjoint from $K_2$. If it met a hole of $K_2$, it would lie in this hole. But $K_1$ contains the point $c/2$ of $K_0$, and $K_0$ does not meet the holes of $K_2$. The same argument applies with $1$ and $2$ exchanged. Let $\widehat K_j$ be the union of $K_j$ and
its holes. The holes of $K$ are pairwise disjoint and do not meet $K$. So $\widehat K_i\cap\widehat K_j=K_i\cap K_j$ for $i\ne j$, as two holes of different pieces are
different: their boundaries lie in $K_i$ and $K_j$, whose intersection is finite. We call a hole of $K$ \emph{new} if it is not a hole of one of the three pieces.

\emph{The side $\alpha$.} The set $\widehat K_0\cup\widehat K_1$ has no holes, since $K_0\cap K_1$ is a point. It meets $\widehat K_2$ in the two points $1/2$ and $R$. So there is exactly one new hole $H$.

\emph{The sides $\beta$ and $\gamma$.} Let $H$ be the component of $\inter P\setminus K$ whose boundary contains $I$. Then $\partial H\subset K\cup\overline I$, and $\overline I\subset e(K)$ by~\eqref{eq:upper}. We claim that $f_0(H)$ and $f_2(H)$ are holes of $K$. Their boundaries lie in $K$, because $f_0(\overline I)\subset f_0(e(K))=K_1$ and $f_2(\overline I)\subset f_2(e(K))=K_0$. By~\eqref{eq:interiors} it remains to show that $f_2(H)$ does not meet $K_1$. If it did, the connected set $K_1$, which contains $c/2\notin f_2(H)$, would meet $\partial f_2(H)\subset K_2\cup f_2(\overline I)$, and hence $f_2(\overline I)$. But $f_2(\overline I)\subset K_0$, and
$K_0\cap K_1=f_0(E)$. As $f_2^{-1}f_0=e$, we would find a point of $e(E)$ in $\overline I$. Now $v(e(c))=2-2a>1$, on $\beta$ the point $e(T)=c+\frac12$ lies outside $[c,T]$, and on $\gamma$ we have $v(e(c+\frac12))=\frac32-2a>1$. So this is impossible. Both holes are new, because the boundary of $f_0(H)$ contains points of $K_0\setminus K_1$ and of
$K_1\setminus K_0$, and the boundary of $f_2(H)$ contains points of $K_2\setminus K_0$ and of $K_0\setminus K_2$. The third piece is excluded too, since it has only two points in common with the other two.

It remains to count. The set $\widehat K_0\cup\widehat K_1$ has exactly one hole, since $K_0\cap K_1$ has two points, and this hole is $f_0(H)$. When we add it we get a continuum without holes that meets $\widehat K_2$ in the two points of $K_0\cap K_2$. So there is exactly one more new hole, and it is $f_2(H)$.

\emph{Conclusion.} Every hole of $K$ is new or the image $f_j(H')$ of another hole $H'$ of $K$, whose diameter is larger by a factor of at least $(\max_j|f_j'|)^{-1}>1$. Since the holes are contained in $P$, we arrive at a new hole after finitely many steps.
\end{proof}

\subsection{Rigid gaskets}

\begin{figure}[!h]
\centering
\includegraphics[width=\textwidth]{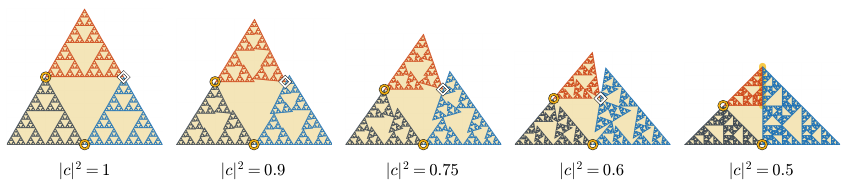}
\caption{The side $\alpha$ from the Sierpi\'nski triangle, $|c|^2=1$, to its other end point $c=(1+i)/2$. For $\frac12<|c|^2<1$ the outer pieces touch in the point $R$, which slides
along a side of $K_2$. In the last picture they share the highlighted segment.}
\label{fig:alpha}
\end{figure}

We now prove part (ii) of Theorem~\ref{thm:B}. Let $c$ lie on $\alpha$ and let $t=2s(1-s)\in(0,\frac12)$. The three pieces of $K$ form a ring (Figure~\ref{fig:alpha}). Any two of them meet in one of the points
\[
 \Delta=\{\tfrac12,\tfrac c2,R\}.
\]

With $q=f_2(t)$ we have $R=f_1(c)=f_2(q)$. So $K_j\cap\Delta=f_j(A_j)$ with
\begin{equation}\label{eq:A}
 A_0=A_1=\{1,c\},\qquad A_2=\{c,q\}.
\end{equation}
We say that a pair of points \emph{separates} $K$ if $K$ without these two points is not connected. The pairs of points of $\Delta$ separate $K$, since each piece meets the
other two only in points of $\Delta$.

\begin{lemma}\label{lem:nocut}
No point separates $K$.
\end{lemma}

\begin{proof}
The polygon $\Gamma$ with vertices $0,1,T,R,c$ is a simple closed curve in $K$, and it contains $1$, $c$ and $q$. Put $\Gamma_0=\Gamma$ and
$\Gamma_{n+1}=\bigcup_jf_j(\Gamma_n)$. As $\Gamma\subset\Gamma_1$ by~\eqref{eq:segments} and~\eqref{eq:moresegments}, these finite graphs increase, and their union is dense in $K$. By induction, no
$\Gamma_n$ has a cut point, because $\Gamma_{n+1}$ is a ring of three connected graphs without cut points in which neighbours share one point and these three points are different. Let
$x\in K$. The sets $\Gamma_n\setminus\{x\}$ are connected and increase, and their union is dense in $K\setminus\{x\}$. So $K\setminus\{x\}$ is connected.
\end{proof}

\begin{lemma}\label{lem:pairs}
\emph{(i)} If two points of $K$ do not lie in a common piece $K_j$, they do not separate $K$.

\emph{(ii)} Let $p,p'\in K_j$ separate $K$, and suppose that $\{p,p'\}\ne f_j(A_j)$. Then the pair $f_j^{-1}(p),f_j^{-1}(p')$ separates $K$, and one of the components that
remain after its removal contains no point of $A_j$.

\emph{(iii)} None of the points $0$, $1$ and $c$ belongs to a separating pair.

\emph{(iv)} $\Delta$ is the only set of three points all of whose pairs separate $K$.
\end{lemma}

\begin{proof}
(i) Every piece contains at most one of the two points and stays connected without it, by Lemma~\ref{lem:nocut}. Two points of $\Delta$ always lie in a common piece. So at least two of the three
points of $\Delta$ remain, and they connect the three pieces.

(ii) Let $M$ be the union of the other two pieces. At most one of the two points lies in $M$, and it belongs to only one of the two pieces of $M$. By Lemma~\ref{lem:nocut} the set $M\setminus\{p,p'\}$ is
connected, and it contains a point of $f_j(A_j)$. If every component of $K_j\setminus\{p,p'\}$ contained a point of $f_j(A_j)$, then $K\setminus\{p,p'\}$ would be connected. So there is a component without such points, and it is not the only component.

(iii) Suppose that $\{0,p\}$ separates $K$. The point $0$ lies only in $K_0$ and does not belong to $\Delta$. By (i) and (ii) the pair $\{0,2p\}$ separates $K$, and repeating this we find $2^np\in K$ for all $n$, which is impossible since $p\ne0$. The points $1=f_2(0)$ and $c=f_1(0)$ also lie in one piece only and outside of $\Delta$. If one of them belonged to a separating pair, then so would $0$, by (i) and (ii).

(iv) Let $\Theta$ be a set of three points all of whose pairs separate $K$. If no piece contains $\Theta$, then by (i) the three pairs lie in three different pieces, every point of $\Theta$ lies in two pieces, and $\Theta=\Delta$.
Suppose that $\Theta\subset K_j$. Then $f_j(A_j)$ is not contained in $\Theta$, since otherwise $f_j(c)$ and the third point of $\Theta$ would separate $K$, and by (ii) the point $c$ would belong to a separating pair. By (ii) all pairs of points in $f_j^{-1}(\Theta)$ separate $K$. We repeat
the argument with this set. Since its diameter is larger by a definite factor, we find after finitely many steps a set of the form $f_j(\Delta)$ all of whose pairs separate $K$. Consider the pair $f_j(c/2),f_j(R)$. It is different from $f_j(A_j)$. The components of $K\setminus\{c/2,R\}$ are
$K_1\setminus\{c/2,R\}$, which is connected by (iii), and $(K_0\cup K_2)\setminus\{c/2,R\}$. The first one contains $c$ and the second one contains $1$ and $q$. So each of them contains a point of $A_j$, in contradiction to (ii).
\end{proof}

The \emph{order} of $K$ at a point $x$ is the smallest number $n$ such that $x$ has arbitrarily small neighbourhoods in $K$ whose boundaries in $K$ have at most $n$ points. For dendrites this agrees with the definition in Section~\ref{sec:family}. If there are $n$ arcs
in $K$ that start at $x$ and have only $x$ in common, then the order at $x$ is at least $n$.

\begin{lemma}\label{lem:order}
The order of $K$ is at most $2$ at $1$ and $c$, and at least $3$ at $q$. It is at most $4$ at $1/2$ and $c/2$, and at least $5$ at $R$.
\end{lemma}

\begin{proof}
The pieces $K_{0^n}$ are neighbourhoods of $0$ and meet the rest of $K$ in the two points $2^{-n}$ and $2^{-n}c$. So the order at $0$ is at most $2$. The same is true at $1=f_2(0)$ and $c=f_1(0)$, since
these points lie in one piece only and are not in $\Delta$. For $1/2=f_0(1)=f_2(c)$ and $c/2=f_0(c)=f_1(1)$ we get the bound $2+2$.

We claim that three arcs in $K$ start at $q=f_2(t)$ and have only $q$ in common. Two of them are the parts of the segment $[1,T]=f_2([0,1])$. To find the third one we show the following. Let $z$ be an inner point of
the segment $S$, and let $z^*$ be a point of $K$, where $(S,z^*)$ is one of the pairs
\[
 ([0,1],c),\qquad([0,c],1),\qquad([0,c],q).
\]
Then some arc in $K$ leads from $z^*$ to $z$ and meets $S$ only in $z$. For $S=[0,1]$, $z^*=c$ and $z=t$ the image of this arc under $f_2$ is the third arc at $q$.

We construct the arc piece by piece. For $S=[0,1]$ and $z^*=c$ we start in $K_1$, which does not meet $S$, since $v\ge1/2$ on $K_1$. If $z<1/2$, we take the segment $[c,c/2]$. It ends at $f_0(c)$, and it remains to join
$c$ to $2z$ in $K$ without meeting $[0,1]$ before $2z$. If $z>1/2$, we take $[c,R]$. It ends at $f_2(q)$, and as $z=f_2(z'c)$ with $z'=2-2z$, it remains to join $q$ to $z'c$ without meeting $[0,c]$ before.
For $S=[0,c]$ and $z=z'c$ we start in $K_2$, which does not meet $S$, since $u\ge1-\frac1{2s}>0$ on $K_2$ by the proof of Lemma~\ref{lem:Q}. If $z'<1/2$, we go from $z^*\in[1,T]$ to $1$ and along $[1,1/2]$ to $f_0(1)$. If $z'>1/2$, we go from $z^*$ along $[1,T]$ and $[T,W]$ to
$R=f_1(c)$. The remaining problem is again one of the three. If $z$ is the midpoint of $S$, go to $f_0(c)$ or $f_0(1)$ as above and follow the
image under $f_0$ of the path $c,R,T,1$ or its reverse. At each step we continue in the piece
containing the chosen half of $S$. Since pieces meet pairwise in a single point, it meets the
preceding arc only at its end and the other half of $S$ only at the midpoint. Thus the path is
simple and avoids $S$ until $z$. In the infinite case, parametrize the arcs on consecutive
intervals of lengths $2^{-1},2^{-2},\ldots$ and send $1$ to $z$. The nested pieces shrink to $z$, so this injection is continuous at $1$. This proves the claim. Together with the images of $[c,0]$ and $[c,R]$ under $f_1$ we obtain five arcs at $R=f_1(c)=f_2(q)$.
\end{proof}

\begin{proof}[Proof of Theorem~\ref{thm:B}]
Part (i) is contained in Propositions~\ref{prop:contacts} and~\ref{prop:holes}, except for the assertion that $K_c$ is a dendrite for $c\in\delta$, which is proved in the next subsection. Let $c$ and $c'$ lie on $\alpha$ and let $g$ be a homeomorphism from $K=K_c$ onto $K'=K_{c'}$. We mark the objects that belong to $c'$ by a prime. By Lemma~\ref{lem:pairs}(iv) we have
$g(\Delta)=\Delta'$. The sets $K_j\setminus\Delta=f_j(K\setminus A_j)$ are connected by Lemma~\ref{lem:pairs}(iii), so they are the components of $K\setminus\Delta$. Hence $g$ maps
the three pieces of $K$ onto the three pieces of $K'$. By Lemma~\ref{lem:order} we have $g(R)=R'$. As $K_0$ is the only piece that does not contain $R$, we get $g(K_0)=K_0'$. At the point $R$ the set $K_1$ has order at most $2$ and $K_2$ has order at least $3$. So $g(K_1)=K_1'$ and
$g(K_2)=K_2'$. Now $(f_j')^{-1}\circ g\circ f_j$ is again a homeomorphism from $K$ onto $K'$, and the same conclusion holds for it. By induction $g(K_w)=K'_w$ for every word $w$, that is,
$g(\pi_c(\omega))=\pi_{c'}(\omega)$ for every address $\omega$. Therefore $K$ and $K'$ have the same contacts, and $c=c'$ by Proposition~\ref{prop:contacts}. It follows that $g$ is the identity.
\end{proof}

For $c=e^{i\pi/3}$ we have $R=T$ and $q=1$. Lemmas~\ref{lem:nocut} and~\ref{lem:pairs} remain true, but all three points of $\Delta$ look alike, and the last argument leaves only the six symmetries of the triangle.

\subsection{Pieces with common segments}

Let $c\in\delta$. Then $K_0\cap K_1$ and $K_0\cap K_2$ are segments and $K_1\cap K_2=\varnothing$. The area of $K$ is zero, because it is at most $(1+s+1/s)/4$ times itself and $s+1/s\le5/2$.

We show that every continuous map $g$ from $K$ to the unit circle has the form $g=e^{i\psi}$ with a continuous real function $\psi$. If $n$ is large, then $g$ is not surjective on any piece of level $n$, and such a function $\psi$ exists on each of these pieces. Suppose that it exists on $K_{w0}$, $K_{w1}$ and $K_{w2}$. On the connected sets $K_{w0}\cap K_{w1}$ and $K_{w0}\cap K_{w2}$ the
functions differ by constant multiples of $2\pi$. We can choose the constants for $K_{w1}$ and $K_{w2}$ in such a way that the functions fit together on $K_w$. By induction we reach $K$. It follows that the complement
of $K$ is connected, by the criterion of Borsuk and Eilenberg~\cite{Eilenberg}. A simple closed curve in $K$ would then have its interior in $K$, which is impossible for a set of area zero. So the locally connected
continuum $K$ is a dendrite. This completes the proof of Theorem~\ref{thm:B}.
\section{The sculpture}\label{sec:sculpture}

\subsection{Its sections}

Let $|c|=1$. Then all three maps in~\eqref{eq:maps} contract by the factor $1/2$. The map $\varphi(y)=c\bar y$ of Section~\ref{sec:family} is the reflection in the line through $0$ and
$1+c$, if $c\ne-1$. It maps $K_c$ onto itself and exchanges $K_1$ and $K_2$. The print file of 2013 consists of $422\,140$ triangles and has height $21$ mm. Its section at the height of $z$ mm is
the set $K_c$ with
\[
 c=e^{i\theta},\qquad \theta=60^\circ+\frac{30^\circ}{21}\,z,
\]
scaled by $38.3\,|1+c|$ mm and thickened by about $0.4$ mm so that it could be printed (Figure~\ref{fig:stack}). The factor $|1+c|$ has a simple meaning. In the coordinate
$x=2-(1+c)y/c$ of the complex trees the trunk is the segment $[0,1]$. Thus the sculpture is a stack of trees with trunks of the same length.

\subsection{Bending without stretching}

\begin{proposition}\label{prop:bend}
Let $K_c$ and $K_{c'}$ have no extra contacts, and let $|c|=|c'|$. Then the homeomorphism from $K_c$ onto $K_{c'}$ that preserves addresses preserves the length of every arc.
\end{proposition}

\begin{proof}
Let $g$ be this homeomorphism. The set $X_n$ in~\eqref{eq:trees} consists of the segments $f_w([0,1])$ and $f_w([0,c])$ with $|w|=n$. It is a tree, because it is connected and lies in a dendrite. The lengths of the segments are $r_w$ and $r_w|c|$, where $r_w=|f_w'|$ depends only on $w$
and on $|c|$. By~\eqref{eq:segments} the points $f_w(\lambda)$ and $f_w(\lambda c)$ with $0\le\lambda\le1$ have addresses that do not depend on $c$. So $g$ maps every segment of $X_n$ isometrically onto the corresponding
segment for $c'$, and it preserves the length of every arc in $X_n$.

Let $X_\infty$ be the union of the trees $X_n$. It is connected and dense in $K_c$. If $x\in K_c$ does not lie in $X_\infty$, then $K_c\setminus\{x\}$ contains the connected dense set $X_\infty$ and is connected, so $x$ is an
end point of the dendrite $K_c$. Therefore the inner points of an arc $A\subset K_c$ lie in $X_\infty$. If $A'\subset A$ is an arc whose end points are inner points of $A$, then both end points of $A'$ lie in some $X_n$. Since arcs in a
dendrite are determined by their end points, $A'\subset X_n$, and $A'$ and $g(A')$ have the same length. We let $A'$ increase to $A$.
\end{proof}

If $K_c$ has no extra contacts, then all arcs in $K_c$ have finite length. Indeed, every point of $X_{n+1}$ can be joined to $X_n$ by a path in some $f_w(X_1)$ of length at most $(1+|c|)r^n$, where $r<1$ is the largest of the three ratios.

By Theorem~\ref{thm:A} and Proposition~\ref{prop:bend}, the sets $K_c$ with $c=e^{i\theta}$ and $60^\circ<\theta<90^\circ$ are one and the same tree in the sense of
intrinsic length. Apart from the scale factor $|1+c|$, going up in the sculpture means bending this tree. Its Hausdorff dimension is always $\log3/\log2$, as for the Sierpi\'nski triangle (Remark~\ref{rem:osc}). The two faces are the limits of this motion. When $\theta$ decreases to $60^\circ$, the points $f_w(R)$ and $f_w(T)$ approach each other for every word $w$, and in the limit infinitely many gaps close simultaneously and become the holes of the Sierpi\'nski triangle. When $\theta$ increases to $90^\circ$,
the branches at every branch point turn until two of them lie on top of each other along a segment. The length of the common segment of $K_0$ and $K_1$ is $1/4$.

The same applies to every circle $|c|=\rho$ that meets $\Omega$. All sets $K_c$ with $c\in\Omega$ on such a circle are isometric with respect to intrinsic length.

\subsection{The film continued}\label{sec:film}

\begin{figure}[t]
\centering
\includegraphics[width=\textwidth]{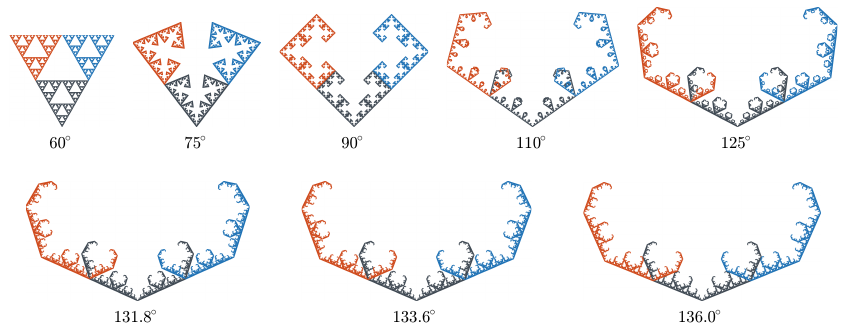}
\caption{The sets $K_c$ with $c=e^{i\theta}$, all drawn at the same scale and in the colours of Figure~\ref{fig:sides}. The sculpture ends at $90^\circ$.
The parameters labelled $75^\circ$ and $133.6^\circ$ are stable. The bottom row shows the two endpoints
of the second stable window and a parameter between them, with angles rounded to one decimal place.}
\label{fig:film}
\end{figure}

The motion can be continued for $\theta>90^\circ$. By~\eqref{eq:window} the parameters $e^{i\theta}$ are not stable until $-\cos\theta$ reaches the value $2/3$. At this moment, for
$c=(-2+i\sqrt5)/3$, the points $f_{022111}(0)$ and $f_{211222}(0)$ coincide. Immediately afterwards no extra contact is left. The dendrite of the sculpture has returned, with the same intrinsic lengths, but with the pieces crossing at every branch point (Section~\ref{sec:second}). An example is
$c=(-20+21i)/29$, with $\theta\approx133.6^\circ$. At $\theta=\arccos(-\xi)\approx136.01555^\circ$ the point $f_{201111}(0)$ reaches the segment from $f_{022}(0)$ to $f_{0221}(0)$, and the window closes. Figure~\ref{fig:film} shows some frames.
\section{The other half-plane}\label{sec:second}

We turn to the parameters with $\re c<0$. First we describe the only domain in the quadrant $\re c<0<\im c$ in which there are no extra contacts. Then we compare the position of its
dendrites in the plane with that of the dendrites that belong to $\Omega$.

\subsection{The domain \texorpdfstring{$\Upsilon$}{Upsilon}}

\begin{figure}[t]
\centering
\includegraphics[width=\textwidth]{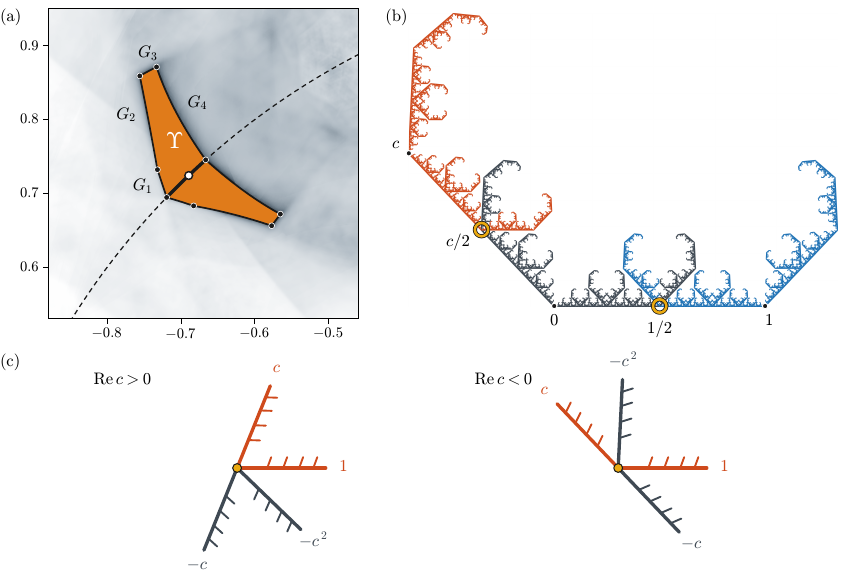}
\caption{(a) The domain $\Upsilon$ and its arc on the unit circle (dashed). The four boundary arcs above the circle lie on the curves $G_j=0$, and the other four are their images under $\Sym$. The background is computed as in Figure~\ref{fig:plane}. (b) The set $K_c$ for the marked parameter $c=(-20+21i)/29$. (c) The branch point $c/2$ for $\re c>0$, where the pieces
touch, and for $\re c<0$, where they cross. The ticks show on which side of an arm the next branches leave.}
\label{fig:second}
\end{figure}

Let $\re c<0$ and put $x=-\re c$ and $s=|c|^2$. We use the polynomials
\begin{equation}\label{eq:G}
\begin{aligned}
 G_1&=4+s-4x-4x^2+2xs-4x^3, & G_2&=4+s-4x-4x^2,\\
 G_3&=32x-8s-4s^2(1+x+x^2)+s^3, & G_4&=12x^2-(8x+3)s+3s^2
\end{aligned}
\end{equation}
and the rectangle
\begin{equation}\label{eq:box}
 B=\bigl\{(x,s):\ \tfrac23\le x\le\tfrac{19}{25},\ 1\le s\le\tfrac{131}{100}\bigr\}.
\end{equation}
Let $\Upsilon_+$ be the set of all $c$ with $\im c>0$ for which $(x,s)$ lies in $B$ and $G_1,G_2,G_3,G_4$ are positive,
and let $\Upsilon=\Upsilon_+\cup\Sym(\Upsilon_+)$ (Figure~\ref{fig:second}).

\begin{proposition}\label{prop:second}
The set $\Upsilon$ is a Jordan domain bounded by eight algebraic arcs, and it contains $(-20+21i)/29$. A parameter $c$ with $\re c<0<\im c$ has no extra contacts if and only if
$c\in\Upsilon$.
\end{proposition}

The proof is given in the appendix. On the boundary arcs with $|c|>1$ one of the polynomials $G_1,G_2,G_3,G_4$ vanishes, and in each case an extra contact between $K_0$ and $K_2$ can be written down (Table~\ref{tab:second}). For the
parameters outside the closure of $\Upsilon$ we find segments in different pieces that meet each other.

\subsection{Touching and crossing}

Let $K=K_c$ have no extra contacts and let $\im c>0$. In this case $K$ is a dendrite, and $c\notin i\R$ by Lemma~\ref{lem:outside} and the symmetry $\Sym$. The four branches at the points $c/2$ and $1/2$ contain the following segments, which start at these points.
\begin{equation}\label{eq:arms}
\begin{array}{c@{\qquad}llll}
 \text{at }c/2: & f_{12}([0,1]), & f_{12}([0,c]), & f_{01}([0,1]), & f_{01}([0,c]),\\[2pt]
 \text{direction:} & 1, & c, & -c, & -c^2;\\[6pt]
 \text{at }1/2: & f_{21}([0,1]), & f_{21}([0,c]), & f_{02}([0,1]), & f_{02}([0,c]),\\[2pt]
 \text{direction:} & 1, & c, & -1/c, & -1 .
\end{array}
\end{equation}
At both points the first two segments lie in one piece and the last two in the other one.

\begin{lemma}\label{lem:onesided}
Let $z$ be a branch point of $K$ that is an inner point of $[0,1]$ or of $[0,c]$. When we pass through $z$ on the segment, coming from $0$, then the two branches at $z$ that do not contain parts of the segment leave to the left in the case of $[0,1]$ and to the right in
the case of $[0,c]$.
\end{lemma}

\begin{proof}
For $z=1/2$ the two branches have the directions $c$ and $-1/c$, and both numbers have positive imaginary part. For $z=c/2$ they have the directions $1$ and $-c^2$. After division by the direction $c$ of the segment we get $1/c$ and $-c$, which have negative imaginary part. Any other
$z$ is the image of a branch point on one of the segments that belongs to a shorter word, because of~\eqref{eq:segments}. The maps $f_0:[0,1]\to[0,\frac12]$ and $f_0:[0,c]\to[0,\frac c2]$ respect the direction of travel and
the type of the segment. The maps $f_2:[0,c]\to[\frac12,1]$ and $f_1:[0,1]\to[\frac c2,c]$ change both. Near $z$ the set $K$ coincides with the piece that contains $z$. So the assertion follows by induction.
\end{proof}

Let $z$ be any branch point of $K$, and consider a branch at $z$. Two arcs that start at $z$ and enter this branch have an initial part in common. We follow such an arc and look at the branch points on it that are close to $z$. If at all of them
the two other branches leave to the left, we give the branch at $z$ the sign $+$, and if they leave to the right, the sign $-$. By Lemma~\ref{lem:onesided} every branch has a sign. At the points $c/2$ and $1/2$ the segments that are images of $[0,1]$ give the sign $+$, and those that are images of
$[0,c]$ give the sign $-$. The same holds at all branch points, since the maps $f_w$ preserve the orientation of the plane.

The signs depend only on cyclic orders. At a branch point of an arc the two other branches leave to the left if they come after the outgoing and before the incoming part of the arc in the anticlockwise order of the branches at this point.

\begin{lemma}\label{lem:signs}
Read the signs of the four branches at a branch point in their cyclic order. If $\re c>0$, they alternate. If $\re c<0$, they do not.
\end{lemma}

\begin{proof}
Let $\theta=\arg c\in(0,\pi)$. At $c/2$ the directions in~\eqref{eq:arms} have the angles $0$, $\theta$, $\theta+\pi$ and $2\theta+\pi$, with the signs $+,-,+,-$. If $\theta<90^\circ$, this is the cyclic order, and the signs alternate. If $\theta>90^\circ$, the last angle is equivalent to $2\theta-\pi$, which lies between $0$ and
$\theta$. The cyclic order of the signs is then $+,-,-,+$. At $1/2$ the angles are $0$, $\theta$, $\pi-\theta$ and $\pi$ with the signs $+,-,+,-$. Again the signs alternate for $\theta<90^\circ$, and for $\theta>90^\circ$ their cyclic order is $+,+,-,-$.
\end{proof}

In the first case the two branches that belong to the same piece are neighbours, and the pieces touch. In the second case they are separated by branches of the other piece, and the pieces cross (Figure~\ref{fig:second}(c)).

\subsection{Proof of Theorem~\ref{thm:C}}

(i) By the proof of Theorem~\ref{thm:A}, Proposition~\ref{prop:second} and Lemma~\ref{lem:outside}, the parameters without extra contacts are exactly the points of the four Jordan domains $\Omega$, $\Upsilon$ and their mirror images. By Lemma~\ref{lem:stable} these are the stable parameters. The four domains lie in different open quadrants, so they are the components of the stable set.

(ii) Let $c\in\Omega$ and $c'\in\Upsilon$. Both sets have only the built-in contacts, so they are homeomorphic by a homeomorphism that preserves addresses. Suppose that a homeomorphism of the plane carries
$K_c$ onto $K_{c'}$. It maps branch points to branch points and branches to branches. If it preserves the orientation, it preserves the cyclic order of the branches at every branch point and hence their signs. If it reverses the orientation, it reverses the cyclic orders and changes all signs. In both cases alternating signs
go to alternating signs, in contradiction to Lemma~\ref{lem:signs}.

(iii) If $c_0$ is not stable, then it has an extra contact by the proof of (i), and Proposition~\ref{prop:overlaps} applies. \qed

\begin{remark}\label{rem:osc}
Bandt and Rao~\cite[Theorem~2]{BandtRao} proved that a connected self-similar set in the plane satisfies the open set condition if its pieces have only finitely many points in common. So the open set condition holds for every parameter without extra contacts, and for such a parameter the Hausdorff dimension $d$
of $K_c$ is the solution of $1+|c|^d+|c|^{-d}=2^d$, see~\cite{Hutchinson}. At the unstable parameter $c=e^{i\pi/3}$ the open triangle with vertices $0,1,c$ still
witnesses the open set condition. By Theorem~\ref{thm:C}(iii), every neighbourhood of an unstable
parameter contains a parameter with an exact overlap $f_{uv}=f_{vu}$, $uv\ne vu$, which precludes the
open set condition. Therefore the stable set is the interior of the set of parameters for which the open set condition holds.
\end{remark}
\section{Questions}\label{sec:questions}

\begin{question}
On the side $\alpha$ all sets are different as topological spaces, and all are rigid. Is the same true on $\beta$ and $\gamma$? There the pieces $K_1$ and $K_2$ are attached to $K_0$ at two points each, and the proof given for
$\alpha$ does not apply.
\end{question}

\begin{question}
What happens on the unit circle between the two stable windows? By Theorem~\ref{thm:C} pieces coincide for a dense set of parameters in a neighbourhood of every inner point of this arc, but this says nothing about the arc itself. For which angles does
$K_{e^{i\theta}}$ satisfy the open set condition?
\end{question}

\begin{question}
The complex trees with multipliers $z$, $-1/2$ and $1/(4z)$ give another family of connected self-similar sets with two built-in contacts~\cite{Master,Preprint}. In computer pictures
large parts of the boundary of its stable set look rough. Are they fractal curves? More generally, for which families of this kind is the boundary of the stable set piecewise algebraic?
\end{question}

\begin{question}
The path from the Sierpi\'nski triangle to the tree with right angles has analogues that start from the other Sierpi\'nski $n$-gons and consist of symmetric trees with $n$ branches~\cite{Early}. According to~\cite{Master}
these paths also belong to families with built-in contacts. Do they lie in open sets of stable parameters, and are the $n$-gons corners of these sets?
\end{question}
\section*{Acknowledgements}
I thank Susanne Kr\"omker, whose guest I was in Heidelberg when the sculpture was made, and Xavier Jarque and N\'uria Fagella, who directed the master's thesis in which the region $\Omega$ first appeared. I thank David Juher and Joan Salda\~na, with whom I worked on this family during my doctorate, Toni Garijo, Mart\'in Sombra and the holomorphic
dynamics group in Barcelona for many discussions, a referee of~\cite{Smooth}, who asked what happens outside the region, and the organizers of the semester programme \emph{Illustrating Mathematics} at ICERM and of the fractal geometry session at the Winter Meeting of the Canadian Mathematical Society, where I continued and presented this work.

\section*{Funding}
The author was supported by a research grant of the Institut de Matem\`atica de la Universitat de Barcelona (2017--2018), by the Grant Programme for Researchers in Training of the Universitat de Girona and Banco Santander (IFUdG 2022--2024), and by project PID2023-146424NB-I00, funded by
MICIU/AEI/10.13039/501100011033 and ERDF/EU. His stay at ICERM in 2019 was supported by the National Science Foundation under grant DMS-1439786 and by the Alfred P. Sloan Foundation under award G-2019-11406.

\section*{Use of AI tools}
The material and the key ideas of this paper are the author's own work: the sculpture, the family $K_c$, the region $\Omega$ with its four sides and the problem of determining the stable set go back to the years 2012--2022~\cite{Early,Master,Preprint,CMS,Smooth}. In 2026 the author carried this work further in
dialogue with ChatGPT and Codex (OpenAI, GPT-6) and with Claude (Anthropic, Claude Opus 5.6). Under his direction these tools assisted in finding and checking proofs, in writing the programs and drawing the figures, and in writing and editing the text. The reason for using them was the large number of exact checks and revisions. The author takes full responsibility for the content of the paper.

\section*{Data and code availability}
The supplementary material contains the program \texttt{second.py} for the finite computations in the appendix, the program \texttt{region.py}, which verifies the algebraic identities in Sections~\ref{sec:family}--\ref{sec:sides}, the program \texttt{areas.py} for the two ratios of areas quoted in the introduction, the sections of the print file shown in Figure~\ref{fig:stack}, and the programs that draw the figures. The author's explorations of 2013--2022 were made with Mathematica.

\appendix
\section{The domain \texorpdfstring{$\Upsilon$}{Upsilon} and the rest of the quadrant}\label{app:second}

This appendix contains the proof of Proposition~\ref{prop:second}. The finite computations are carried out with integers by the program \texttt{second.py} of the supplementary material. They are described here in such a way that they can be repeated
independently.

\subsection{Notation}

Let $\re c<0$ and put $\zeta=-c$, so that $x=\re\zeta>0$ and $s=|\zeta|^2$. We divide all points of $K$ by $c$. The set $Y=K/c$ is the attractor of the maps
\begin{equation}\label{eq:hmaps}
 h_0(y)=\tfrac12y,\qquad h_1(y)=1+\tfrac\zeta2y,\qquad h_2(y)=\tfrac1\zeta\bigl(\tfrac12y-1\bigr).
\end{equation}
For a word $w$ let $[w]=h_w(0)$ and $Y_w=h_w(Y)$. In particular $[\varnothing]=0$, $[1]=1$ and $[2]=-1/\zeta$. By~\eqref{eq:segments} the segments from $0$ to $[1]$ and to $[2]$ lie in $Y$. Hence
\begin{equation}\label{eq:pieces}
 \text{the segment from }[w]\text{ to }[wj]\text{ lies in }Y_w\qquad(j=1,2).
\end{equation}
All points $[w]$ are polynomials in $\zeta$ and $1/\zeta$ with rational coefficients. For two such expressions put
\[
 \br pq=\frac{\im(p\,\bar q)}{\im\zeta} .
\]
Because of $\zeta\bar\zeta=s$ and $\zeta^2=2x\zeta-s$ this is a polynomial in $x$, $s$ and $1/s$. It does not change when $\zeta$ is replaced by $\bar\zeta$. So it does not matter in which half-plane $c$ lies.

\subsection{The shape of \texorpdfstring{$\Upsilon$}{Upsilon}}\label{app:shape}

\begin{lemma}\label{lem:shape}
The set $\Upsilon$ is a Jordan domain bounded by eight algebraic arcs.
\end{lemma}

\begin{proof}
For $1\le s\le\frac{131}{100}$ let $r(s)$ be the smaller one of the positive zeros of $G_1(\,\cdot\,,s)$ and $G_2(\,\cdot\,,s)$. Both polynomials are positive at $x=0$ and decrease for $x>0$. In the rectangle $B$ the polynomial $G_4$ increases with $x$ and decreases with $s$. Let $\ell(s)$ be its zero. We have
$G_4(\frac23,s)=\frac13(s-1)(9s-16)\le0$ and $G_2(0.756,s)<0$, so that $\frac23\le\ell(s)$ and $r(s)<0.756$. Moreover $G_1,G_2,G_4>0$ at $x=0.719$ for $s\le1.16$ and at $x=0.74$ for $s\ge1.16$. Hence $\ell(s)<r(s)$, the function $\ell$ increases, and on $B$ the inequalities $G_1,G_2,G_4>0$ describe the
interval $\ell(s)<x<r(s)$. As $G_1-G_2=2x(s-2x^2)$, the positive zeros of $G_1$ and $G_2$ coincide only for $s=8-4\sqrt3=1.07\ldots$, where $x=\sqrt3-1$. The smaller zero is that of $G_1$ before this value of $s$ and that of $G_2$ after it.

On $B$ we have $0<\partial G_3/\partial x<23$ and $\partial G_3/\partial s<-21$, and the slopes $dx/ds$ of the curves $x=\ell(s)$ and $x=r(s)$ are less than $0.56$. So $G_3$ decreases with $s$ along both curves. At $s=1.29$ we have $\ell>0.732$ and $G_3(0.732,s)>0$. At $s=1.30$ we have $\ell<0.734<0.754<r$ and $G_3(0.734,s)<0<G_3(0.754,s)$. At
$s=1.31$ we have $G_3(0.756,s)<0$. Since $G_3$ increases with $x$, it has exactly one zero on each of the two curves, on $x=\ell(s)$ for some $s$ between $1.29$ and $1.30$ and on $x=r(s)$ for some $s$ between $1.30$ and $1.31$. Hence $\Upsilon_+$ is bounded by a segment of the line $s=1$ and by four arcs on which $G_1$, $G_2$, $G_3$ and $G_4$ vanish in this order. The set $\Upsilon$ consists of two such regions that are joined along an open arc of the circle $|c|=1$.
\end{proof}

At $s=1$ the conditions $G_4>0$ and $G_1>0$ become $4x(3x-2)>0$ and $5-2x-4x^2-4x^3>0$, and they imply $G_2>0$ and $G_3>0$ for $\frac23<x<\frac{19}{25}$. This gives~\eqref{eq:window}. All polynomials are positive at $x=20/29$, $s=1$.

\subsection{Contacts on the boundary}

\begin{table}[b]
\tbl{Extra contacts on the arcs of $\partial\Upsilon$ with $|c|\ge1$. In each row $[w]=[v]+\lambda([vj]-[v])$.}
{\begin{tabular}{@{}cccccl@{}}\toprule
curve & $w$ & $v$ & $j$ & $\lambda$ & value of $\lambda$ on the curve\\ \midrule
$G_1=0$ & $201111$ & $022$ & $1$ & $P_4$ & $P_4=2+\frac14s^2-s(1+x+x^2)$\\[2pt]
 & $2121111$ & $0221$ & $2$ & $-P_4$ & \\[2pt]
$G_2=0$ & $20111$ & $022$ & $1$ & $P_3$ & $P_3=2-s(1+x)$\\[2pt]
 & $212111$ & $0221$ & $2$ & $-P_3$ & \\[2pt]
$G_3=0$ & $21001111$ & $022111$ & $2$ & $S$ & $S=-2+s(1+x)+8(1+x)/s-32x^2/s^2$\\[2pt]
$G_4=0$ & $211222$ & $022111$ & $1$ & $Q_4$ & $Q_4=4(2s-3x)/s^2$\\ \bottomrule
\end{tabular}}
\label{tab:second}
\end{table}

\begin{lemma}\label{lem:arcs}
If $c$ lies on the boundary of $\Upsilon$, then $K$ has an extra contact.
\end{lemma}

This is also a part of Lemma~\ref{lem:rest}. Here we give the contacts explicitly.

\begin{proof}
By the symmetry $\Sym$ we may assume that $|c|\ge1$. Put
\[
\begin{aligned}
 P_3&=2-2\zeta+\zeta^2+\tfrac12\zeta^3, & Q_4&=6\zeta^{-1}-8\zeta^{-2}+6\zeta^{-3},\\
 P_4&=P_3+\tfrac14\zeta^4, & S&=-\tfrac12\zeta^3-\zeta^2-2\zeta-2+4\zeta^{-1}-8\zeta^{-2}.
\end{aligned}
\]
The identities $[w]=[v]+\lambda([vj]-[v])$ of Table~\ref{tab:second} hold for all $\zeta$. Up to positive factors, $\br{\lambda}1$ is equal to $-G_1$, $-G_2$, $G_3$ and $-G_4$ for $\lambda=P_4,P_3,S,Q_4$. So $\lambda$ is real on the corresponding curve, and it has the value given in the last column.

On all of $B$ the expressions for $P_3$ and $P_4$ in the last column lie between $-1$ and $1$, as one sees with the substitution~\eqref{eq:substitution} below. By the proof of Lemma~\ref{lem:shape} the arc $G_3=0$ of $\partial\Upsilon$ lies in $0.732\le x\le0.756$, $1.29\le s\le1.31$, and there the same method gives $0<S<1$. On $G_4=0$ we have $\frac{2s}3-\frac{s^2}{12}<x\le\frac{2s}3$, because $G_4$ increases with $x$ for $x>\frac s3$, and $G_4(\frac{2s}3,s)=3s(s-1)\ge0$ and
$12\,G_4(\frac{2s}3-\frac{s^2}{12},s)=s(s^3-8s^2+36s-36)<0$. Hence $0\le Q_4<1$.

If $P_n<0$, we use the second row for
this curve. We conclude that $[w]$ lies on the segment from $[v]$ to $[vj]$, and by~\eqref{eq:pieces} it is a common point of $Y_2$ and $Y_0$. This gives a contact in which one address begins with $022$, and such a contact is not built-in. The value $Q_4=0$ occurs only for $s=1$ and $x=2/3$. There $[211222]=[022111]$.
\end{proof}

\subsection{Separation inside the domain}

\begin{table}[b]
\tbl{Left, triangles that contain the points $[w]$. Right, pairs of pieces $Y_u,Y_{u'}$ separated by a line in the direction $\zeta^k$, with the sign $\sigma$ in~\eqref{eq:sep}.}
{\begin{tabular}{@{}cc@{\hskip 9mm}cccc@{\hskip 6mm}cccc@{}}\toprule
$w$ & triangle & $u$ & $u'$ & $k$ & $\sigma$ & $u$ & $u'$ & $k$ & $\sigma$\\ \midrule
$1^5$ & $\varnothing,1^4,2^4$ & $01$ & $2$ & $1$ & $-$ & $022$ & $21012$ & $0$ & $+$\\
$122$ & $\varnothing,1,2^4$ & $00$ & $2$ & $0$ & $-$ & $022$ & $21001$ & $0$ & $+$\\
$1222$ & $\varnothing,1,2^4$ & $021$ & $21$ & $0$ & $-$ & $022$ & $21000$ & $-4$ & $-$\\
$12222$ & $\varnothing,1^2,2^2$ & $0201$ & $211$ & $-1$ & $-$ & $022$ & $21002$ & $-1$ & $+$\\
$211$ & $\varnothing,1^4,2$ & $0200$ & $211$ & $-1$ & $-$ & $022$ & $2102$ & $-1$ & $+$\\
$2111$ & $\varnothing,1^4,2^2$ & $0202$ & $211$ & $1$ & $+$ & $022$ & $212$ & $-2$ & $+$\\
$21111$ & $\varnothing,1^4,2^2$ & $020$ & $212$ & $-2$ & $+$ & $02$ & $20$ & $-2$ & $+$\\
$2^5$ & $1^4,2^4,2$ & $022$ & $211$ & $1$ & $+$ & $02$ & $22$ & $-3$ & $+$\\
 & & $022$ & $21011$ & $1$ & $+$ & $1$ & $2$ & $-2$ & $+$\\
 & & $022$ & $21010$ & $1$ & $+$ & & & & \\ \bottomrule
\end{tabular}}
\label{tab:lines}
\end{table}

\begin{lemma}\label{lem:inside}
If $c\in\Upsilon$, then $K$ has no extra contacts.
\end{lemma}

\begin{proof}
We may assume that $c\in\Upsilon_+$. Let $V=\{\varnothing,1,1^2,1^3,1^4,2^4,2^3,2^2,2\}$, where $1^2=11$ and so on, and let $L$ be the convex hull of the nine points $[v]$ with $v\in V$. We claim that
$Y\subset L$. Since $L$ is convex, it is enough to show that $h_j$ maps the points $[v]$ into $L$. For $j=0$ this is clear, because $0\in L$. For $j=1,2$ the words $jv$ that do not belong to $V$ are $12$, $21$ and the eight words on the left of Table~\ref{tab:lines}. The points $[12]=\frac12$ and $[21]=-\frac1{2\zeta}$ are midpoints of
segments in $L$, and each of the other points $[w]$ lies in the triangle whose vertices belong to the three words $v_1,v_2,v_3$ given in the table. This is expressed by four inequalities for each $w$, namely
$\br{[r]-[p]}{[q]-[p]}>0$ for $(p,q,r)=(v_1,v_2,v_3),(v_1,v_2,w),(v_2,v_3,w),(v_3,v_1,w)$.

The right part of the table lists pairs of words $(u,u')$ for which
\begin{equation}\label{eq:sep}
 \sigma\,\bigl\langle [uv]-[u'v'],\,\zeta^k\bigr\rangle>0\qquad\text{for all }v,v'\in V.
\end{equation}
These inequalities show that a line in the direction $\zeta^k$ separates $h_u(L)$ from $h_{u'}(L)$. So $Y_u\cap Y_{u'}=\varnothing$. The pair $(1,2)$ gives $K_1\cap K_2=\varnothing$. The other $18$ pairs and the pair $(020,210)$ form a partition of all pairs of addresses that begin with $0$ and $2$. Every contact between $Y_0$ and $Y_2$
is therefore of the form $020\omega\sim210\tau$. Since $f_{02}(y)=\frac12-\frac y{4c}$ and $f_{21}(y)=\frac12+\frac y4$, the equation $f_{02}(y)=f_{21}(y')$ is linear and homogeneous in $y$ and $y'$. As $f_0(y)=y/2$, with $020\omega\sim210\tau$ also $02\omega\sim21\tau$ is a contact. It must begin in the same way, and
repeating this we find that $\omega=\tau=0^\infty$. Hence $K_0\cap K_2=\{1/2\}$. By~\eqref{eq:E} this means that $E=\{c\}$, and Lemma~\ref{lem:test} applies.

It remains to verify the $8\cdot4+19\cdot9^2=1571$ inequalities. After multiplication by a power of $s$ and a positive number they are inequalities $P>0$ for $899$ different polynomials $P(x,s)$ that have coprime integer coefficients and are not divisible by $s$. We substitute
\begin{equation}\label{eq:substitution}
 x=\frac{50+57y}{75(1+y)},\qquad s=\frac{100+131z}{100(1+z)},\qquad 0\le y,z\le\infty,
\end{equation}
which parametrizes the rectangle $B$, and multiply by the smallest powers of the denominators that give a polynomial in $y$ and $z$. For $885$ of the polynomials $P$ all coefficients obtained in this way are positive. Four polynomials are $G_1,G_2,G_3,G_4$. For each of the remaining ten there are $j\in\{1,2,3,4\}$ and
$\mu\in\{\frac12,1,8\}$ such that all coefficients obtained from $P-\mu G_j$ are nonnegative.
\end{proof}

\subsection{The rest of the quadrant}

\begin{table}[b]
\tbl{Pairs $u,v$ for the segment test. For each $u$ all words $v$ in the same row are used.}
{\begin{tabular}{@{}cl@{}}\toprule
$u$ & $v$\\ \midrule
$02$ & $201$, $2011$, $20111$, $2121$, $21211$, $212111$, $210011$, $2100111$, $2101111$\\[2pt]
$022$ & $21011$\\[2pt]
$0221$ & $21$, $21001$\\[2pt]
$0222$ & $21111$, $2101111$\\[2pt]
$02111$ & $21$\\[2pt]
$02211$ & $2112$, $21122$, $21001$, $210011$, $2100111$\\[2pt]
$021111$ & $21$, $211$\\[2pt]
$022111$ & $2112$, $21122$, $210011$\\ \bottomrule
\end{tabular}}
\label{tab:segments}
\end{table}

\begin{lemma}\label{lem:rest}
If $\re c<0<\im c$ and $c$ does not lie in $\Upsilon$, then $K$ has an extra contact.
\end{lemma}

\begin{proof}
By the symmetry $\Sym$ we may assume that $1\le s<4$. We also have $0<x<\sqrt s$. We cover this set by finitely many sets on which a segment in $Y_0$ meets a segment in $Y_2$.

\emph{Segments.} For a word $u$ that ends in the digit $j\in\{1,2\}$ we consider the segment from $p=[u]$ to $p'=[uj]$ in $Y_u$. For a second word $v$ let $q$ and $q'$ be the corresponding end points, and let $d=p'-p$ and $d'=q'-q$. By Cramer's rule the two segments have a common point if the five numbers
\begin{equation}\label{eq:cross}
 \br d{d'},\quad \br{q-p}{d'},\quad \br{p'-q}{d'},\quad \br{q-p}d,\quad \br{p-q'}d
\end{equation}
are all nonnegative or all nonpositive and the first one is not zero. We use the $25$ pairs of words in Table~\ref{tab:segments}. In each pair, $u$ is not the beginning of $020^\infty$ or $v$ is not the beginning of $210^\infty$. So a common point always yields an extra contact.

\emph{Broken lines.} For $(u,v)=(02111,21)$ and $(02211,210011)$ we also use the broken lines $p_0,p_1,p_2$ and $q_0,q_1,q_2$ whose vertices are obtained from $u$ and $v$ by appending the digit $1$ up to two times. Let $d_i=p_{i+1}-p_i$ and $d_j'=q_{j+1}-q_j$. Suppose that
the eight numbers
\begin{equation}\label{eq:turning}
 \br{q_0-p_i}{d_i},\quad\br{p_2-q_j}{d_j'},\quad\br{p_i-q_2}{d_i},\quad\br{q_j-p_0}{d_j'}\qquad(i,j\in\{0,1\})
\end{equation}
are all positive or all negative. Then the broken lines meet. To see this, let $p(\lambda)$ and $q(\mu)$ with $0\le\lambda,\mu\le2$ run through them with constant speed on every segment, and let $(\lambda,\mu)$ run anticlockwise around the boundary of the parameter square, beginning with the side $\mu=0$. We follow the difference
$D=p(\lambda)-q(\mu)$. Let $\dot D$ be its derivative along the boundary. Up to positive factors, $\br{\dot D}{D}$ takes on the four sides of the square the values listed in~\eqref{eq:turning}, in this order. So $D$ does not vanish on the boundary and turns in the same direction all the time. Its winding number is therefore not zero, and $D$ has a zero in the square.

\emph{The covering.} We start with the four rectangles that are cut out of $[0,2]\times[1,4]$ by the lines $x=\frac12,\frac23,\frac{19}{25}$. A rectangle is finished if on all of it one of the following alternatives holds: one of the segment tests with one of the two signs; one of the two tests with broken lines; the inequality $x^2\ge s$ or the inequality $s\ge4$; or, if the rectangle lies in $B$,
the inequalities $G_2,G_3,G_4>0$. The signs of the polynomials on a rectangle are determined with the coefficients of a substitution as in~\eqref{eq:substitution}, now with the end points of the rectangle. There are $72$ polynomials, up to positive factors and signs. A rectangle that is not finished is divided into four equal ones. After six divisions we also call a rectangle finished if every combination of the signs that are
still open satisfies one of the alternatives. Here a combination may be disregarded if
\[
 \varepsilon A>0,\quad\varepsilon A'\le0,\quad\varepsilon(sA-2xA')\le0,\qquad A=2s+s^2-8x,\quad A'=4s-s^2+4xs-16x^2,
\]
for $\varepsilon=1$ or $\varepsilon=-1$, because this is impossible for $x\ge0$ and $s>0$. The procedure stops after $12$ divisions, and it uses $1944$ rectangles. The numbers of rectangles after $0,1,2,\ldots$ divisions are
\[
 4,\ 16,\ 32,\ 72,\ 204,\ 368,\ 612,\ 76,\ 60,\ 104,\ 192,\ 148,\ 56 .
\]

\emph{The last inequality.} We are left with the points of $B$ at which $G_2,G_3,G_4>0$. If also $G_1>0$, then $c\in\Upsilon$. Let $G_1\le0$. The five numbers~\eqref{eq:cross} for $u=02$ and $v=212111$ have the signs of $-N_1,-N_2,N_3,G_2,-G_1$, where
\[
 N_1=x(s-2x^2),\qquad N_2=4s+s^2+4xs-16x^2=\frac{8+2s}xN_1-sG_2,\qquad N_3=sN_2-32N_1 .
\]
From $G_1=G_2+2N_1\le0$ we get $N_1\le-\frac12G_2<0$ and $N_2<0$. Moreover $-sG_2\ge2sN_1$, and hence
\[
 N_3\ge\Bigl(\frac{s(8+2s)}x+2s^2-32\Bigr)N_1>0,
\]
since the bracket is at most $1.31\cdot10.62\cdot1.5+2\cdot1.31^2-32<0$. So the two segments meet.
\end{proof}

Proposition~\ref{prop:second} follows from Lemmas~\ref{lem:shape}, \ref{lem:inside} and~\ref{lem:rest}.

\begin{thebibliography}{99}

\bibitem{Bandt} C. Bandt, \emph{On the Mandelbrot set for pairs of linear maps}, Nonlinearity 15 (2002), pp.~1127--1147.

\bibitem{BandtHung} C. Bandt and N.V. Hung, \emph{Fractal $n$-gons and their Mandelbrot sets}, Nonlinearity 21 (2008), pp.~2653--2670.

\bibitem{BandtMekhontsev} C. Bandt and D. Mekhontsev, \emph{Elementary fractal geometry. New relatives of the Sierpi\'nski gasket}, Chaos 28 (2018), 063104.

\bibitem{BandtRao} C. Bandt and H. Rao, \emph{Topology and separation of self-similar fractals in the plane}, Nonlinearity 20 (2007), pp.~1463--1474.

\bibitem{BandtRetta} C. Bandt and T. Retta, \emph{Topological spaces admitting a unique fractal structure}, Fund. Math. 141 (1992), pp.~257--268.

\bibitem{BarnsleyHardin} M.F. Barnsley and D.P. Hardin, \emph{A Mandelbrot set whose boundary is piecewise smooth}, Trans. Amer. Math. Soc. 315 (1989), pp.~641--659.

\bibitem{BarnsleyHarrington} M.F. Barnsley and A.N. Harrington, \emph{A Mandelbrot set for pairs of linear maps}, Phys. D 15 (1985), pp.~421--432.

\bibitem{BMS} D. Broomhead, J. Montaldi, and N. Sidorov, \emph{Golden gaskets: variations on the Sierpi\'nski sieve}, Nonlinearity 17 (2004), pp.~1455--1480.

\bibitem{CKW} D. Calegari, S. Koch, and A. Walker, \emph{Roots, Schottky semigroups, and a proof of Bandt's conjecture}, Ergodic Theory Dynam. Systems 37 (2017), pp.~2487--2555.

\bibitem{Charatonik} J.J. Charatonik, \emph{Monotone mappings of universal dendrites}, Topology Appl. 38 (1991), pp.~163--187.

\bibitem{CharatonikDilks} W.J. Charatonik and A. Dilks, \emph{On self-homeomorphic spaces}, Topology Appl. 55 (1994), pp.~215--238.

\bibitem{DeLeo} R. De Leo, \emph{On the exponential growth of norms in semigroups of linear endomorphisms and the Hausdorff dimension of attractors of projective iterated function systems}, J. Geom. Anal. 25 (2015), pp.~1798--1827.

\bibitem{Chaos} R.L. Devaney, \emph{Chaos in the Classroom}, Boston University, 1995. Available at \url{https://math.bu.edu/DYSYS/chaos-game/chaos-game.html}.

\bibitem{DRS} R.L. Devaney, M. Moreno Rocha, and S. Siegmund, \emph{Rational maps with generalized Sierpinski gasket Julia sets}, Topology Appl. 154 (2007), pp.~11--27.

\bibitem{DST} D. Drozdov, M. Samuel, and A. Tetenov, \emph{On deformation of polygonal dendrites preserving the intersection graph}, Art Discrete Appl. Math. 4 (2021), \#P2.07.

\bibitem{DuchesneMonod} B. Duchesne and N. Monod, \emph{Structural properties of dendrite groups}, Trans. Amer. Math. Soc. 371 (2019), pp.~1925--1949.

\bibitem{Eilenberg} S. Eilenberg, \emph{Transformations continues en circonf\'erence et la topologie du plan}, Fund. Math. 26 (1936), pp.~61--112.

\bibitem{ERS} K.I. Ero\u{g}lu, S. Rohde, and B. Solomyak, \emph{Quasisymmetric conjugacy between quadratic dynamics and iterated function systems}, Ergodic Theory Dynam. Systems 30 (2010), pp.~1665--1684.

\bibitem{Early} B. Espigul\'e, \emph{Generalized self-contacting symmetric fractal trees}, Symmetry Cult. Sci. 24 (2013), pp.~320--338.

\bibitem{JMM} B. Espigul\'e, \emph{The Sierpinski SuperFractal}, 2014 Joint Mathematics Meetings Exhibition of Mathematical Art, Baltimore, 2014. Available at \url{https://gallery.bridgesmathart.org/exhibitions/2014-joint-mathematics-meetings/geonat}.

\bibitem{Master} B. Espigul\'e, \emph{Complex trees and their families of connected self-similar sets}, Master's thesis, Universitat de Barcelona, 2018. Available at \url{https://hdl.handle.net/2445/129385}.

\bibitem{Preprint} B. Espigul\'e, \emph{Families of connected self-similar sets generated by complex trees}, preprint (2019), arXiv:1902.11282v4.

\bibitem{CMS} B. Espigul\'e, \emph{Complex trees: structural stability of connected self-similar sets}, talk and poster at the 2019 Winter Meeting of the Canadian Mathematical Society, Toronto, December 2019. Abstract available at \url{https://www2.cms.math.ca/Events/winter19/abs/fga}.

\bibitem{Smooth} B. Espigul\'e, \emph{Smooth variations on the Sierpinski triangle: a remarkable family of connected self-similar sets}, unpublished manuscript, superseded by the present paper, and talk at the 7th Cornell Conference on Analysis, Probability, and Mathematical Physics on Fractals, June 2022. Abstract of the talk available at \url{https://alexander-teplyaev.uconn.edu/cornell7/speakers/}.

\bibitem{Interpolations} B. Espigul\'e, \emph{Explicit interpolations among the Sierpi\'nski, Rauzy, and Apollonian gaskets}, preprint (2026), arXiv:2606.23278.

\bibitem{Hare} K.G. Hare, \emph{More variations on the Sierpi\'nski sieve}, Canad. J. Math. 62 (2010), pp.~543--562.

\bibitem{Hata} M. Hata, \emph{On the structure of self-similar sets}, Japan J. Appl. Math. 2 (1985), pp.~381--414.

\bibitem{Hutchinson} J.E. Hutchinson, \emph{Fractals and self-similarity}, Indiana Univ. Math. J. 30 (1981), pp.~713--747.

\bibitem{Lyubich} M.Yu. Lyubich, \emph{Some typical properties of the dynamics of rational maps}, Russian Math. Surveys 38 (1983), no. 5, pp.~154--155.

\bibitem{MandelbrotFrame} B.B. Mandelbrot and M. Frame, \emph{The canopy and shortest path in a self-contacting fractal tree}, Math. Intelligencer 21 (1999), no. 2, pp.~18--27.

\bibitem{MSS} R. Ma\~n\'e, P. Sad, and D. Sullivan, \emph{On the dynamics of rational maps}, Ann. Sci. \'Ec. Norm. Sup\'er. (4) 16 (1983), pp.~193--217.

\bibitem{SamuelTetenovVaulin} M. Samuel, A. Tetenov, and D. Vaulin, \emph{Self-similar dendrites generated by polygonal systems in the plane}, Sib. \`Elektron. Mat. Izv. 14 (2017), pp.~737--751.

\bibitem{Silvestri} S. Silvestri, \emph{Sierpi\'nski gaskets Julia set and postcritically finite fractals}, preprint (2026), arXiv:2611.30261.

\bibitem{Slodkowski} Z. S\l odkowski, \emph{Holomorphic motions and polynomial hulls}, Proc. Amer. Math. Soc. 111 (1991), pp.~347--355.

\bibitem{SteemsonWilliams} K. Steemson and C. Williams, \emph{Generalised Sierpinski triangles}, preprint (2018), arXiv:\allowbreak1803.00411.

\bibitem{Taylor} T.D. Taylor, \emph{Topological bar-codes of fractals: a new characterization of symmetric binary fractal trees}, Banach Center Publ. 84 (2009), pp.~181--216.

\bibitem{TaylorBeauty} T. Taylor, \emph{The beauty of the symmetric Sierpinski relatives}, in \emph{Proceedings of Bridges 2018: Mathematics, Art, Music, Architecture, Education, Culture}, 2018, pp.~163--170. Available at \url{http://archive.bridgesmathart.org/2018/bridges2018-163.pdf}.

\bibitem{TYD} A. Tetenov, I. Yudin, and D. Drozdov, \emph{Self-similar dendrites with finite boundary and P-sprouts}, preprint (2026), arXiv:2605.11833.

\bibitem{TysonWu} J.T. Tyson and J.-M. Wu, \emph{Quasiconformal dimensions of self-similar fractals}, Rev. Mat. Iberoam. 22 (2006), pp.~205--258.

\bibitem{NKS} S. Wolfram, \emph{A New Kind of Science}, Wolfram Media, Champaign, IL, 2002, Chapter~8.

\end{thebibliography}
\end{document}